\documentclass[11pt]{article}

\usepackage{iftex}
\ifpdf\else
  \ifXeTeX\else
    \PassOptionsToPackage{dvipdfmx}{geometry}
    \PassOptionsToPackage{dvipdfmx}{graphics}
    \PassOptionsToPackage{dvipdfmx}{color}
    \PassOptionsToPackage{dvipdfmx}{hyperref}
  \fi
\fi
\usepackage[a4paper,margin=30mm]{geometry}
\usepackage{amsmath,amssymb,amsthm,mathtools}
\usepackage{bm}
\usepackage{enumitem}
\ifPDFTeX
  \usepackage{microtype}
\else
  \ifLuaTeX
    \usepackage{microtype}
  \else
    \ifXeTeX
      \usepackage{microtype}
    \fi
  \fi
\fi
\usepackage[
        hypertexnames=false,
        hyperindex,
        bookmarks=false,
        colorlinks=true,
        linkcolor=magenta,
        citecolor=magenta,
        urlcolor=blue
]{hyperref}
\usepackage{url}
\usepackage{listings}
\lstdefinestyle{magmacode}{
  basicstyle=\footnotesize\ttfamily,
  columns=fullflexible,
  keepspaces=true,
  showstringspaces=false,
  breaklines=true,
  frame=single,
  framesep=4pt
}
\usepackage{color}
\newif\ifshowchanges
\showchangesfalse
\DeclareRobustCommand{\revision}[1]{{\ifshowchanges\color{red}\fi#1}}
\newif\ifshowadded
\showaddedfalse
\DeclareRobustCommand{\added}[1]{{\ifshowadded\color{blue}\fi#1}}
\newcommand{\addedbegin}{\begingroup\ifshowadded\color{blue}\fi}
\newcommand{\addedend}{\endgroup}
\DeclareRobustCommand{\addressline}{\newline\hspace*{1.8em}}
\DeclareRobustCommand{\contactemail}[1]{\href{mailto:#1}{\nolinkurl{#1}}}

\newtheorem{maintheorem}{Theorem}[section]
\newtheorem{theorem}{Theorem}[subsection]
\newtheorem{proposition}[theorem]{Proposition}
\newtheorem{lemma}[theorem]{Lemma}

\newtheorem{mainconjecture}[maintheorem]{Conjecture}

\theoremstyle{definition}

\newtheorem{example}[theorem]{Example}

\theoremstyle{remark}
\newtheorem{remark}[theorem]{Remark}

\numberwithin{equation}{subsection}

\newcommand{\laterref}[2]{\ifcsname r@#1\endcsname\ref{#1}\else#2\fi}

\title{Supersingular hyperelliptic curves of genus~4:\\[2pt]
{\large A construction via generalized Howe curves in every odd characteristic}}

\author{Shushi Harashita\thanks{Faculty of Environment and Information Sciences,
Yokohama National University,\addressline
79-7 Tokiwadai, Hodogaya-ku, Yokohama 240-8501, Japan.
\contactemail{harashita-shushi-nr@ynu.ac.jp}}
\and Momonari Kudo\thanks{Department of Information and Communication Engineering,
Fukuoka Institute of Technology,\addressline
3-30-1 Wajiro-higashi, Higashi-ku, Fukuoka 811-0295, Japan.
\contactemail{m-kudo@fit.ac.jp}}
\and Tomoki Moriya\thanks{Information Technology R\&D Center,
Mitsubishi Electric Corporation,\addressline
5-1-1 Ofuna, Kamakura, Kanagawa 247-8501, Japan.
\contactemail{Moriya.Tomoki@bp.MitsubishiElectric.co.jp}}}
\date{\today}

\begin{document}
\makeatletter
\begingroup
\let\@fnsymbol\@arabic
\setlength{\footnotesep}{15pt}
\maketitle
\endgroup
\makeatother

\vspace{-3mm}
\begin{abstract}
Supersingular elliptic curves and supersingular curves of genus $2$ exist in every positive characteristic.
In every odd characteristic, both hyperelliptic and nonhyperelliptic supersingular curves of genus $3$ are known to exist, as are nonhyperelliptic supersingular curves of genus $4$.
We prove that for every odd prime $p$ there exists a supersingular hyperelliptic curve of genus $4$ over $\overline{\mathbb F}_p$ whose automorphism group contains a dihedral group of order $8$.
The curves we construct are generalized Howe curves with two isomorphic supersingular quotients of genus $2$.
\end{abstract}



\section{Introduction}\label{sec:intro}

Let $p$ be an odd prime and put $k=\overline{\mathbb F}_p$.
Unless otherwise specified, by a curve given by an affine equation we mean its nonsingular projective model.
A curve of genus $g$ over $k$ is called \emph{supersingular} if its Jacobian is isogenous over $k$ to a product of $g$ supersingular elliptic curves.
We call the curve \emph{superspecial} if its Jacobian is isomorphic to such a product as an abelian variety over $k$.

The existence of supersingular elliptic curves in every positive characteristic goes back to Deuring~\cite{Deuring}.
Supersingular curves of genus $2$ also exist in every positive characteristic.
In characteristic $2$, this follows from the construction of supersingular curves of every positive genus by van der Geer and van der Vlugt~\cite[Theorem~2.1]{vdGvdV}.
For $p=3$, the curve $y^2=x^5+1$ is supersingular~\cite[Section~1]{kudo2020existence}.
For $p>3$, the mass formula of Ibukiyama--Katsura--Oort~\cite[Proposition~3.1]{IKO} implies the existence of a superspecial curve of genus $2$.
Every curve of genus $2$ is hyperelliptic.
In genus $3$, one can ask separately for hyperelliptic and nonhyperelliptic supersingular curves.
Oort~\cite[Theorems~1.10 and~1.12]{Oort} showed that in odd characteristic the supersingular locus in the moduli space of smooth curves of genus $3$ has dimension $2$, whereas its intersection with the hyperelliptic locus has dimension $1$.
Thus both types of supersingular curves exist in every odd characteristic.

Kudo--Harashita--Senda~\cite{kudo2020existence} proved the existence of a supersingular curve of genus $4$ in every positive characteristic.
For $p>3$, their construction uses Howe curves obtained from fiber products of two elliptic curves over the projective line (see Howe~\cite[Theorem~2.1]{Howe}).
These Howe curves are nonhyperelliptic~\cite[Lemma~2.1]{KHH}.
Pries~\cite{Pries} later gave a geometric proof of the existence of supersingular curves of genus $4$ in every positive characteristic.
For every odd prime $p$, including $p=3$, Dragutinovi\'c~\cite[Corollary~1.4]{Dragutinovic} proved that there exists a supersingular curve of genus $4$ with trivial automorphism group.
Such a curve is necessarily nonhyperelliptic, since every hyperelliptic curve admits a nontrivial involution.

Supersingular hyperelliptic curves of genus $4$ were also known for certain congruence classes of $p$.
For example, Li--Mantovan--Pries--Tang~\cite[arXiv version, (2.1) and Theorem~5.1]{LMPT} showed that the curve $y^N=x(x-1)$ is supersingular for $N=9$ when $p\equiv2\pmod3$ and for $N=10$ when $p\equiv2,3,4\pmod5$.
In both cases, rewriting the equation as $(2x-1)^2=1+4y^N$ exhibits the curve as a hyperelliptic curve of genus $4$.
Together these two congruence conditions cover all odd primes except those with $p\equiv1\pmod{15}$.
In odd characteristic, a result of Achter--Pries~\cite[Corollary~3.16]{AP} implies that the supersingular locus in the moduli space of smooth hyperelliptic curves of genus $4$ has dimension at most $2$ (see~\cite[Lemma~3.2]{Dragutinovic}).
This upper bound leaves open the question of whether the locus is nonempty in every odd characteristic.

We consider hyperelliptic curves of genus $4$ whose automorphism groups contain a subgroup isomorphic to the dihedral group $\mathbf D_4$ of order $8$.
In their work on the enumeration of superspecial hyperelliptic curves of genus $4$, Ohashi--Kudo~\cite{OK} studied a family of such curves with two isomorphic quotients of genus $2$.
For $p\geq19$ with $p\neq41$, they conjectured the existence of a \emph{superspecial} hyperelliptic curve of genus $4$ whose full automorphism group is isomorphic to $\mathbf D_4$~\cite[arXiv version, Conjecture~1(1)]{OK}.
We prove that this family contains a supersingular curve in every odd characteristic.

\begin{maintheorem}[Main theorem]\label{thm:main}
For every odd prime $p$, there exists a supersingular hyperelliptic curve $H$ of genus $4$ over $k=\overline{\mathbb F}_p$ such that $\operatorname{Aut}_k(H)$ contains a subgroup isomorphic to the dihedral group $\mathbf D_4$ of order $8$.
More precisely, for suitable $\lambda,\mu\in k$ with $\lambda\neq\mu$ and $\lambda,\mu\notin\{2,-2\}$, one may take
\[
 H=H_{\lambda,\mu}:\quad y^2=(x^2-1)(x^4+\lambda x^2+1)(x^4+\mu x^2+1).
\]
\end{maintheorem}

The starting point of the proof is the isomorphism between the two quotients of genus $2$ of $H_{\lambda,\mu}$.
In Section~\ref{sec:family}, we describe this isomorphism and show that the Jacobian of $H_{\lambda,\mu}$ is isogenous to the square of the Jacobian of either quotient.
We then change coordinates on the projective line so that the branch points of one quotient are $1,\pm U,\pm V,\infty$.
In Section~\ref{sec:coeff}, we use this model to express the supersingularity criterion in terms of three homogeneous polynomials $h_0,h_1,h_2$ in the coordinates $[U:V:T]$ of the projective plane.

In Section~\ref{sec:plane}, we show that at every affine common zero of $h_0,h_1,h_2$ the quintic defining the genus-$2$ model is automatically square-free.
We also recover $\lambda$ and $\mu$ from any such zero.
It therefore suffices to prove that there exists an affine common zero.

For this purpose we intersect the two plane curves $h_0=0$ and $h_1=0$.
In Sections~\laterref{sec:zs}{5} and~\laterref{sec:axes}{6}, we compute their intersection multiplicities at infinity.
The finiteness of these multiplicities also rules out common components, allowing us to apply B\'ezout's theorem.
In Section~\laterref{sec:affine}{7}, we bound the contribution of the intersection points at which $h_2$ does not vanish.
After subtracting this contribution and the contribution at infinity, we obtain a positive sum of intersection multiplicities over the affine common zeros of all three forms.
This proves Theorem~\ref{thm:main}.
\revision{Several coefficient identities used below also occur in the companion paper~\cite{KudoG5}, which treats supersingular curves of genus five with a prescribed elliptic quotient.
For completeness, proofs of these identities are included in both papers.}

\addedbegin
We close this introduction with a remark on moduli.
Let $\mathcal H_4$ denote the moduli space of smooth hyperelliptic curves of genus $4$ over $k$, which is irreducible of dimension $7$, and let $\mathcal H_4^{\mathrm{ss}}\subset\mathcal H_4$ be the closed subset parametrizing supersingular curves.
Theorem~\ref{thm:main} states that $\mathcal H_4^{\mathrm{ss}}$ is nonempty for every odd prime $p$.
Together with the purity theorem of de Jong--Oort~\cite{dJO} and the upper bound of Achter--Pries recalled above, this implies that every irreducible component of $\mathcal H_4^{\mathrm{ss}}$ has dimension $1$ or $2$ (Proposition~\ref{prop:ss-bounds} below).
On the other hand, the supersingular locus in the moduli space $\mathcal A_4$ of principally polarized abelian varieties of dimension $4$ has dimension $4$ by Li--Oort~\cite{LO}.
Since $\dim\mathcal A_4=10$, a naive dimension count for its intersection with the image of $\mathcal H_4$ under the Torelli map predicts the dimension $7+4-10=1$.

\begin{mainconjecture}\label{conj:dim}
For every odd prime $p$, every irreducible component of the supersingular locus $\mathcal H_4^{\mathrm{ss}}$ has dimension $1$.
\end{mainconjecture}

The corresponding statement in genus $3$ is the theorem of Oort quoted above.
In Section~\ref{sec:moduli}, we discuss Conjecture~\ref{conj:dim} in more detail and collect some related problems.\par
\addedend
\section{Generalized Howe curves and the reduction to genus~$2$}\label{sec:family}

We retain the notation $p$ and $k$ of Section~\ref{sec:intro}.
Throughout this section, let $\lambda,\mu\in k$ satisfy $\lambda\neq\mu$ and $\lambda,\mu\notin\{2,-2\}$.
We consider the family in Theorem~\ref{thm:main}.

\subsection{The dihedral action and the two quotient curves}\label{subsec:dihedral}

Put
\begin{equation}\label{eq:family}
 \begin{aligned}
 f(u)&=(u-1)(u^2+\lambda u+1)(u^2+\mu u+1),\\
 H_{\lambda,\mu}&:\quad y^2=f(x^2),
 \end{aligned}
\end{equation}
and consider the two curves
\[
 C_1:\quad y_1^2=f(u),\qquad C_2:\quad y_2^2=vf(v).
\]
We identify $u$ and $v$ with the same coordinate on $\mathbb P^1$.
The two double covers of $\mathbb P^1$ have the five roots of $f$ as their common branch points.
The remaining branch point is $\infty$ for $C_1$ and $0$ for $C_2$.
In particular, the covers give distinct quadratic extensions of $k(u)$, so their fiber product is irreducible.

On the open subset of $C_1\times_{\mathbb P^1} C_2$ where $y_1\neq0$, the function $x=y_2/y_1$ satisfies $x^2=u=v$.
Conversely, on $H_{\lambda,\mu}$ we may take $u=v=x^2$, $y_1=y$ and $y_2=xy$.
Thus $H_{\lambda,\mu}$ is birational to the fiber product and is a generalized Howe curve in the sense of Katsura--Takashima~\cite[Section~4]{KT}.
For the two quotients, see also~\cite{OKH} and~\cite[arXiv version, Section~2.3 and the proof of Lemma~3.1.1]{OK}.

\begin{lemma}\label{lem:g4-jacobians}
The curve $H=H_{\lambda,\mu}$ is hyperelliptic of genus $4$, and $\operatorname{Aut}_k(H)$ contains a subgroup isomorphic to $\mathbf D_4$.
Moreover, $C_1$ and $C_2$ are isomorphic over $k$, and
\[
 \operatorname{Jac}(H)\sim
 \operatorname{Jac}(C_1)\times\operatorname{Jac}(C_2)
 \simeq\operatorname{Jac}(C_1)^2
\]
over $k$, where $\sim$ denotes isogeny.
\end{lemma}

\begin{proof}
The two quadratic factors of $f$ have nonzero discriminants $\lambda^2-4$ and $\mu^2-4$, and neither has $0$ or $1$ as a root.
Since their difference is $(\lambda-\mu)u$, they have no common root.
Thus $f$ has five distinct nonzero roots.
Each has two distinct square roots in $k$, so $f(x^2)$ is square-free of degree $10$.
It follows that $H$ has genus $4$.
Similarly, $f(u)$ and $vf(v)$ are square-free of degrees $5$ and $6$, respectively, so $C_1$ and $C_2$ both have genus $2$.

Let $\tau(x,y)=(x,-y)$ be the hyperelliptic involution of $H$, and choose $i\in k$ with $i^2=-1$.
The symmetry of the two quadratic factors of $f$ gives $u^5f(1/u)=-f(u)$.
In particular, $f(1/x^2)=-f(x^2)/x^{10}$, so
\[
 \sigma(x,y)=(-x,y),\qquad
 r(x,y)=\left(\frac{1}{x},\frac{iy}{x^5}\right)
\]
define automorphisms of $H$.
They satisfy
\[
 r^2=\tau,\qquad \sigma^2=1,\qquad \sigma r\sigma=r^{-1}.
\]
Hence $r$ has order $4$.
Every power of $r$ sends $x$ to either $x$ or $1/x$, so $\sigma\notin\langle r\rangle$.
These relations give $\langle r,\sigma\rangle\simeq\mathbf D_4$.

The quotient maps by $\sigma$ and $\sigma\tau$, respectively, are
\[
 \pi_1(x,y)=(x^2,y)\in C_1,\qquad
 \pi_2(x,y)=(x^2,xy)\in C_2.
\]
Indeed, in each case one recovers the function field of $H$ by adjoining $x$, and the indicated involution fixes the two coordinates of the image and sends $x$ to $-x$.
Since $r\sigma r^{-1}=\sigma\tau$, the automorphism $r$ induces an isomorphism $C_1\xrightarrow{\sim}C_2$.
The equality
\[
 \pi_2(r(x,y))=\left(\frac{1}{x^2},\frac{iy}{x^6}\right)
\]
shows that this isomorphism is given by $(u,y_1)\mapsto(1/u,iy_1/u^3)$.
It covers the change of coordinate $u\mapsto1/u$ on the base.
Finally, since $\sigma$ is an involution distinct from $\tau$, Katsura--Takashima~\cite[Theorem~1]{KT} show that
\[
 (\pi_{1*},\pi_{2*})\colon\operatorname{Jac}(H)
 \longrightarrow\operatorname{Jac}(C_1)\times\operatorname{Jac}(C_2)
\]
\revision{is a decomposed Richelot isogeny, of degree $2^4$.}
The assertion follows from $C_1\simeq C_2$.
\end{proof}

Supersingularity is invariant under isogeny, and an abelian variety is supersingular if and only if its square is supersingular.
It follows from Lemma~\ref{lem:g4-jacobians} that $H_{\lambda,\mu}$ is supersingular if and only if $C_1$ is supersingular.
\revision{Since the isogeny has degree prime to $p$, it also preserves superspeciality.
Thus $H_{\lambda,\mu}$ is superspecial if and only if $C_1$ is superspecial.}
\ifcsname r@app:quotients\endcsname
A direct calculation of the quotient maps and the isogeny is given in Appendix~\ref{app:quotients}.
\fi

\subsection{A M\"obius transformation for the genus-$2$ quotient}\label{subsec:mobius}

Write $(u,y)$ for the affine coordinates on $C_1$.
The two roots of each of $u^2+\lambda u+1$ and $u^2+\mu u+1$ are reciprocal to one another.
We seek a coordinate in which the two roots in each pair differ only by sign.
This will allow us to write the product of the two quadratic factors as a polynomial in the square of the new coordinate.

\begin{lemma}\label{lem:mobius}
Choose $U,V\in k$ satisfying
\begin{equation}\label{eq:UV}
 U^2=\frac{\lambda-2}{\lambda+2},\qquad
 V^2=\frac{\mu-2}{\mu+2}.
\end{equation}
Then the curve of genus $2$ given by
\[
 C_1:\quad y^2=(u-1)(u^2+\lambda u+1)(u^2+\mu u+1)
\]
is isomorphic over $k$ to the curve
\begin{equation}\label{eq:C1_transformed}
 Y^2=(X-1)(X^2-U^2)(X^2-V^2).
\end{equation}

Conversely, for any $U,V\in k$ satisfying
\[
 UV(U^2-V^2)(U^2-1)(V^2-1)\neq0,
\]
there exists a unique pair $(\lambda,\mu)\in k^2$ satisfying $\lambda\neq\mu$, $\lambda,\mu\notin\{2,-2\}$ and~\eqref{eq:UV}, given by
\begin{equation}\label{eq:g4-inverse-parameters}
 \lambda=2\frac{1+U^2}{1-U^2},\qquad
 \mu=2\frac{1+V^2}{1-V^2}.
\end{equation}
\end{lemma}

\begin{proof}
First put $w=u-1$ to move the branch point $1$ to $0$.
We have
\begin{align*}
 u^2+\lambda u+1
 &=(w+1)^2+\lambda(w+1)+1=w^2+(\lambda+2)w+(\lambda+2),\\
 u^2+\mu u+1
 &=(w+1)^2+\mu(w+1)+1=w^2+(\mu+2)w+(\mu+2).
\end{align*}
Thus the equation of $C_1$ becomes
\[
 y^2=w\bigl(w^2+(\lambda+2)w+(\lambda+2)\bigr)
       \bigl(w^2+(\mu+2)w+(\mu+2)\bigr).
\]
In each quadratic factor the coefficient of $w$ equals the constant term.
Reversing the coefficients therefore gives a quadratic whose leading and linear coefficients are equal.
After division by their leading coefficients, both quadratics will have the same linear term, so a single translation will complete the square in both of them.

Accordingly, put $w=1/W$ and multiply the equation by $W^6$.
With $Y_0=W^3y$ we obtain
\begin{align*}
 Y_0^2
 &=W\bigl((\lambda+2)W^2+(\lambda+2)W+1\bigr)
     \bigl((\mu+2)W^2+(\mu+2)W+1\bigr)\\
 &=(\lambda+2)(\mu+2)W
   \left(W^2+W+\frac{1}{\lambda+2}\right)
   \left(W^2+W+\frac{1}{\mu+2}\right).
\end{align*}
For $\lambda$ we have
\[
 W^2+W+\frac{1}{\lambda+2}
 =\left(W+\frac12\right)^2-\frac{\lambda-2}{4(\lambda+2)}
 =\frac14\left((2W+1)^2-\frac{\lambda-2}{\lambda+2}\right),
\]
and the same identity holds with $\mu$ in place of $\lambda$.
This suggests taking $X=2W+1$.
The two factors of $1/4$ and the substitution $W=(X-1)/2$ give
\[
 Y_0^2=\frac{(\lambda+2)(\mu+2)}{32}(X-1)
        \left(X^2-\frac{\lambda-2}{\lambda+2}\right)
        \left(X^2-\frac{\mu-2}{\mu+2}\right).
\]
Since $p$ is odd and $(\lambda+2)(\mu+2)\neq0$, the factor $(\lambda+2)(\mu+2)/32$ is a nonzero element of the algebraically closed field $k$.
Writing $Y_0=\sqrt{(\lambda+2)(\mu+2)/32}\,Y$, we obtain
\begin{equation}\label{eq:key-genus2}
 Y^2=(X-1)
      \left(X^2-\frac{\lambda-2}{\lambda+2}\right)
      \left(X^2-\frac{\mu-2}{\mu+2}\right).
\end{equation}
Substituting~\eqref{eq:UV} gives~\eqref{eq:C1_transformed}.
The composite change of coordinate on $\mathbb P^1$ is
\[
 X=2W+1=\frac{2}{u-1}+1=\frac{u+1}{u-1}.
\]
All these changes of variables are birational over $k$ and hence induce an isomorphism of the nonsingular projective models.

For the converse, observe that the M\"obius transformation
\[
 z\longmapsto\frac{z-2}{z+2}
\]
sends $2,-2,\infty$ to $0,\infty,1$, respectively.
It therefore induces a bijection
\[
 k\smallsetminus\{2,-2\}
 \longrightarrow k\smallsetminus\{0,1\},
 \qquad z\longmapsto\frac{z-2}{z+2},
\]
whose inverse is given by
\[
 z\longmapsto2\frac{1+z}{1-z}.
\]
Since $U^2$ and $V^2$ are distinct elements of $k\smallsetminus\{0,1\}$, their inverse images give the required parameters in~\eqref{eq:g4-inverse-parameters}.
\end{proof}

\begin{remark}\label{rem:mobius}
The M\"obius transformation in Lemma~\ref{lem:mobius} conjugates the involution $u\mapsto1/u$ to $X\mapsto-X$, since
\[
 \frac{1/u+1}{1/u-1}=-\frac{u+1}{u-1}.
\]
Thus the two pairs of reciprocal branch points map to $\{U,-U\}$ and $\{V,-V\}$, respectively.
The remaining branch points $1$ and $\infty$ are interchanged.
\end{remark}

By Lemmas~\ref{lem:g4-jacobians} and~\ref{lem:mobius}, to prove Theorem~\ref{thm:main}, it suffices to find $U,V\in k$ for which the right-hand side of~\eqref{eq:C1_transformed} is square-free and the resulting curve of genus $2$ is supersingular.
Indeed, the square-freeness condition is equivalent to
\[
 UV(U^2-V^2)(U^2-1)(V^2-1)\neq0,
\]
so the corresponding parameters $\lambda,\mu$ can be recovered by~\eqref{eq:g4-inverse-parameters}.

\section{Equations for supersingularity and the line at infinity}\label{sec:coeff}

We continue to work over $k=\overline{\mathbb F}_p$, where $p$ is an odd prime.
We now regard the parameters $U,V$ in~\eqref{eq:C1_transformed} as indeterminates and introduce a third indeterminate $T$.
We use $[U:V:T]$ as homogeneous coordinates on $\mathbb P^2$.
Setting $T=1$ on the affine chart $T\neq0$ recovers the model in Section~\ref{sec:family}, and $T=0$ is the line at infinity.

\subsection{The Hasse--Witt matrix and the three equations}\label{subsec:g4-criterion}

Put
\[
 F(X):=(X-T)(X^2-U^2)(X^2-V^2),\qquad e:=\frac{p-1}{2},
\]
and write
\[
 F(X)^e=\sum_{j=0}^{5e}\gamma_j X^j,\qquad \gamma_j\in k[U,V,T].
\]
As in \cite{kudo2020existence}, we define
\begin{equation}\label{eq:g4-M-def}
 M:=\begin{pmatrix}a&b\\c&d\end{pmatrix}
   =\begin{pmatrix}
       \gamma_{p-1}&\gamma_{2p-1}\\
       \gamma_{p-2}&\gamma_{2p-2}
     \end{pmatrix}.
\end{equation}
For a matrix or column vector, a superscript $(p)$ denotes the entrywise $p$-th power.

Suppose for the moment that we specialize $U,V,T$ to elements of $k$ for which $F(X)$ is square-free.
Let $C$ be the resulting curve of genus $2$ given by $Y^2=F(X)$.
We use column vectors for the action of Frobenius on $H^1(C,\mathcal O_C)$.
With respect to the basis dual to $dX/Y,\,X\,dX/Y$ under Serre duality, the Hasse--Witt matrix has $(i,j)$-entry $\gamma_{pj-i}$, so it is precisely the specialization of $M$ in~\eqref{eq:g4-M-def} (see~\cite[Proposition~2.3 and Remark~2.7]{CelikEtAl}).
In particular, Frobenius sends a column vector $\bm v$ to $M\bm v^{(p)}$.
Its second iterate sends $\bm v$ to $MM^{(p)}\bm v^{(p^2)}$.
For the order of the factors in this product and the relation between the Hasse--Witt and Cartier--Manin matrices, see Achter--Howe~\cite[Sections~1.2 and~2.3--2.4]{AH}.

For a curve of genus $2$, the $p$-rank is $\operatorname{rank}(MM^{(p)})$, and $p$-rank zero is equivalent to supersingularity~\cite[Proposition~2.9 and Remark~2.10]{CelikEtAl}.
Consequently, in every odd characteristic, including $p=3$, we have
\[
 C\text{ is supersingular}\quad\Longleftrightarrow\quad MM^{(p)}=0.
\]
For $p>3$, compare~\cite[(1.5) and Lemma~1.1(i)]{IKO} and the conventions in~\cite[Remark~2.2]{kudo2020existence}.

Following the matrix calculation in the proof of~\cite[Proposition~2.3]{kudo2020existence}, put
\begin{equation}\label{eq:g4-h-def}
 h_0:=ad-bc,\qquad h_1:=ab^{p-1}+d^p,\qquad h_2:=a^p+c^{p-1}d.
\end{equation}
Then, at any specialization of the parameters,
\begin{equation}\label{eq:g4-matrix-criterion}
 MM^{(p)}=0\quad\Longleftrightarrow\quad h_0=h_1=h_2=0.
\end{equation}
Indeed, if $MM^{(p)}=0$, taking determinants gives $h_0^{p+1}=0$ and hence $h_0=0$.
Whenever $h_0=0$, we may use $ad=bc$ to write
\[
 MM^{(p)}
 =\begin{pmatrix}
    a^{p+1}+bc^p&ab^p+bd^p\\
    ca^p+dc^p&cb^p+d^{p+1}
   \end{pmatrix}
 =\begin{pmatrix}
    ah_2&bh_1\\
    ch_2&dh_1
   \end{pmatrix}.
\]
If the first column of this product vanishes, then $h_2=0$ unless $a=c=0$, in which case $h_2=0$ by definition.
The same argument applied to the second column gives $h_1=0$, including the case $b=d=0$.
Conversely, if $h_0=h_1=h_2=0$, the displayed identity gives $MM^{(p)}=0$.

The equivalence~\eqref{eq:g4-matrix-criterion} involves only the entries of $M$, so it remains valid even when $F(X)$ has a multiple root.
This allows us to study $h_0,h_1,h_2$ as polynomials on the entire parameter space.
We will apply the geometric criterion for supersingularity only after establishing that $F(X)$ is square-free at the affine common zeros.

For the rest of the paper put $\ell:=\lfloor e/2\rfloor$.
The cases $e=2\ell$ and $e=2\ell+1$ are equivalent to $p\equiv1\pmod4$ and $p\equiv3\pmod4$, respectively.

\subsection{Coefficient formulas and the degrees of $h_0,h_1,h_2$}\label{subsec:g4-coefficients}\label{subsec:g4-degrees}

To apply B\'ezout's theorem, we will need the total degrees of $h_0,h_1$ as well as those of $b,d$.
We therefore begin by determining the total degrees of the four entries of $M$.

To this end, we derive an explicit formula for the coefficient $\gamma_j$ of $X^j$ in $F(X)^e$.
Since $T$ occurs only in the factor $(X-T)^e$ of $F(X)^e$, it is convenient to expand this factor separately.

We first expand $(X^2-U^2)^e(X^2-V^2)^e$ as a polynomial in $X^2$.
Put
\[
 S:=U^2+V^2,\qquad Q:=U^2V^2,\qquad
 G(z):=(z-U^2)(z-V^2)=z^2-Sz+Q,
\]
and define $s_r=s_r(U,V)$ by
\begin{equation}\label{eq:Gm}
 G(z)^e=\sum_{r=0}^{2e}s_r z^{2e-r} \in k[U,V,T][z].
\end{equation}
We set $s_r=0$ for $r<0$ or $r>2e$, and $\binom ei=0$ for $i<0$ or $i>e$.
Expanding the two factors of $G(z)^e$ by the binomial theorem and comparing the coefficients of $z^{2e-r}$, we obtain
\begin{equation}\label{eq:g4-s-explicit}
 s_r=(-1)^r\sum_{\substack{i+j=r\\0\leq i,j\leq e}}
             \binom ei\binom ej U^{2i}V^{2j}.
\end{equation}
In particular, each term in $s_r$ has total degree $2r$ in $U,V$, and $s_0=1$.

We now restore the factor $(X-T)^e$.
Substituting $z=X^2$ in~\eqref{eq:Gm}, we obtain
\begin{align*}
 F(X)^e
 &=(X-T)^eG(X^2)^e=\left(\sum_{i=0}^e\binom ei(-T)^i X^{e-i}\right)
   \left(\sum_{r=0}^{2e}s_r X^{4e-2r}\right)\\
 &=\sum_{i=0}^e\sum_{r=0}^{2e}
   \binom ei(-T)^i s_r X^{5e-i-2r}.
\end{align*}
The exponent of $X$ in the summand indexed by $(i,r)$ is $5e-i-2r$.
Thus this summand contributes to the coefficient $\gamma_j$ of $X^j$ precisely when $i+2r=5e-j$.
Consequently, for $0\leq j\leq5e$, we obtain
\begin{equation}\label{eq:g4-gamma}
 \gamma_j=
 \sum_{\substack{i+2r=5e-j\\0\leq i\leq e,\ 0\leq r\leq2e}}
 \binom ei(-T)^i s_r.
\end{equation}
By~\eqref{eq:g4-s-explicit}, each monomial occurring in $s_r$ has total degree $2r$ in $U,V$.
Hence each monomial occurring in the summand $\binom ei(-T)^i s_r$ in~\eqref{eq:g4-gamma} has total degree $i+2r=5e-j$ in $U,V,T$.
Consequently, $\gamma_j$ is either zero or homogeneous of total degree $5e-j$.

For a fixed $j$, the exponent $i$ of $T$ determines $r=(5e-j-i)/2$ uniquely.
Since $s_r$ is independent of $T$, distinct summands in~\eqref{eq:g4-gamma} involve distinct powers of $T$ and hence cannot cancel each other.
Moreover, since $0\leq i\leq e<p$, the binomial coefficient $\binom ei$ is nonzero in $k$.
We therefore examine the nonvanishing of $s_r$ for $0\leq r\leq2e$.
We can check all these coefficients at once by taking $U=V=1$.
The two factors of $G$ then coincide, so $G(z)^e$ specializes to $(z-1)^{2e}$ with $2e=p-1$.
In characteristic $p$ we obtain
\[
 \sum_{r=0}^{2e}s_r(1,1)z^{2e-r}
 =(z-1)^{p-1}=\frac{z^p-1}{z-1}
 =\sum_{r=0}^{2e}z^{2e-r}.
\]
Comparing coefficients gives
\begin{equation}\label{eq:g4-s-at-one}
 s_r(1,1)=1\qquad(0\leq r\leq2e).
\end{equation}
Thus each $s_r$ in this range is a nonzero homogeneous polynomial of total degree $2r$.
We use $U=V=1$ only to exhibit a nonzero value of each $s_r$, so the repeated root of $G$ at this specialization causes no difficulty.

We are now ready to determine the total degrees of the four entries of $M$.

\begin{lemma}\label{lem:g4-entry-degrees}
The entries $a,b,c,d$ of~\eqref{eq:g4-M-def} are nonzero homogeneous polynomials in $U,V,T$ of total degrees
\[
 \deg a=3e,\qquad \deg b=e-1,\qquad
 \deg c=3e+1,\qquad \deg d=e.
\]
\end{lemma}

\begin{proof}
As observed immediately after~\eqref{eq:g4-gamma}, each nonzero $\gamma_j$ is homogeneous of total degree $5e-j$ in $U,V,T$.
Using $p=2e+1$, we obtain the following table.
\[
 \begin{array}{c|cccc}
   &a=\gamma_{p-1}&b=\gamma_{2p-1}
   &c=\gamma_{p-2}&d=\gamma_{2p-2}\\ \hline
 j&2e&4e+1&2e-1&4e\\
 5e-j&3e&e-1&3e+1&e
 \end{array}
\]
It therefore remains to show that none of these four entries is the zero polynomial.

By~\eqref{eq:g4-gamma} and~\eqref{eq:g4-s-at-one}, specializing $U=V=1$ gives
\[
 \gamma_j(1,1,T)=
 \sum_{\substack{i+2r=5e-j\\0\leq i\leq e,\ 0\leq r\leq2e}}
 \binom ei(-T)^i.
\]
To establish the nonvanishing of $\gamma_j$, it suffices to find one nonzero coefficient of this polynomial in $T$.

For each of the four indices $j$ in the above table, we have $e\leq2e-1\leq j\leq4e+1\leq5e$, since $e\geq1$.
In particular, $0\leq5e-j\leq4e$.

We first examine the constant term in $T$, which corresponds to $i=0$.
If $j\equiv e\pmod2$, then $5e-j$ is even, so that $r=\frac{5e-j}{2}$ is an integer satisfying $0\leq r\leq2e$.
Hence the constant term is $\binom e0=1 \neq 0$.

If $j\not\equiv e\pmod2$, then $5e-j$ is odd, so the equation $2r=5e-j$ has no integer solution.
Thus the constant term vanishes.
We therefore examine the coefficient of $T$.
Taking $i=1$ gives $r=\frac{5e-j-1}{2}$, which is an integer satisfying $0\leq r\leq2e$.
Hence the coefficient of $T$ is $-\binom e1=-e\neq0$ since $1\leq e<p$.

In summary, for each of the four indices $j$, we have
\begin{equation}\label{eq:g4-gamma-at-one}
 \gamma_j(1,1,T)\equiv
 \begin{cases}
  1&\text{if }j\equiv e\pmod2,\\
  -eT&\text{if }j\not\equiv e\pmod2
 \end{cases}
 \pmod{T^2}.
\end{equation}
Here, in the first case, the coefficient of $T$ vanishes since $i+2r=5e-j$ implies that $i$ is even.
Thus $a,b,c,d$ are all nonzero polynomials, and their total degrees are given by the last row of the above table.
\end{proof}

We now use the degrees of the entries of $M$ (Lemma \ref{lem:g4-entry-degrees}) to determine the degrees of $h_0,h_1,h_2$.
In the course of the proof we also evaluate $h_0$ at $[1:1:0]$.
We will use this value in Section~\laterref{sec:plane}{4} to rule out common components.

\begin{proposition}\label{prop:degrees}
The polynomials $h_0,h_1,h_2$ defined in \eqref{eq:g4-h-def} are nonzero homogeneous forms in $U,V,T$ of total degrees
\[
 \deg h_0=4e,\qquad \deg h_1=pe,\qquad \deg h_2=3pe.
\]
Moreover,
\begin{equation}\label{eq:g4-h0-at-infinity}
 h_0(1,1,0)=(-1)^e\neq0.
\end{equation}
\end{proposition}

\begin{proof}
By Lemma~\ref{lem:g4-entry-degrees}, the four entries of $M$ are nonzero homogeneous polynomials.
The products $ad$ and $bc$ in $h_0$ have the same total degree, since $3e+e=(e-1)+(3e+1)=4e$.
For $h_1=ab^{p-1}+d^p$, the corresponding equality is $3e+(p-1)(e-1)=3e+2e(e-1)=pe$.
For $h_2=a^p+c^{p-1}d$, we likewise have $3ep=(p-1)(3e+1)+e$.

It remains to verify that none of $h_0,h_1,h_2$ is the zero polynomial.
For this purpose, it suffices to find, for each polynomial, a specialization at which it does not vanish.
For $h_0$, we set $T=0$ in~\eqref{eq:g4-gamma-at-one}.
The indices $2e,4e$ of $a,d$ are even and the indices $4e+1,2e-1$ of $b,c$ are odd.
Thus at $(U,V,T)=(1,1,0)$ we have
\[
 (a,b,c,d)=
 \begin{cases}
  (1,0,0,1)&\text{if }e=2\ell\ \bigl(i.e.,\ p\equiv1\pmod4\bigr),\\
  (0,1,1,0)&\text{if }e=2\ell+1\ \bigl(i.e.,\ p\equiv3\pmod4\bigr),
 \end{cases}
\]
so that $h_0(1,1,0)=(-1)^e\neq0$.

To treat $h_1$ and $h_2$ together, we set $U=0$.
By~\eqref{eq:g4-s-explicit}, $s_r(0,V)=0$ for $r>e$ and $s_e(0,V)=(-1)^eV^{2e}$.
Thus every nonzero summand in~\eqref{eq:g4-gamma} satisfies $i+2r\leq3e$, with equality only for $i=r=e$.
The entries $a=\gamma_{2e}$ and $c=\gamma_{2e-1}$ require $i+2r=3e$ and $3e+1$, respectively, so
\[
 a(0,V,T)=(-T)^es_e(0,V)=T^eV^{2e},\qquad c(0,V,T)=0.
\]
If we also set $V=0$, then $s_0(0,0)=1$ and $s_r(0,0)=0$ for all $r>0$.
Since $d=\gamma_{4e}$, the summation condition in~\eqref{eq:g4-gamma} is $i+2r=5e-4e=e$.
Thus only the summand with $r=0$ and hence $i=e$ survives, giving
\[
 d(0,0,T)=\binom ee(-T)^es_0(0,0)=(-T)^e.
\]
Substitution into~\eqref{eq:g4-h-def} with $T=1$ gives
\begin{equation}\label{eq:g4-axis-values}
 h_2(0,V,1)=V^{2ep},\qquad h_1(0,0,1)=(-1)^{ep}.
\end{equation}
In particular, $h_2(0,1,1)=1$ and $h_1(0,0,1)\neq0$.
\end{proof}

\subsection{The restriction of $M$ to the line at infinity}\label{subsec:g4-infinity}

In Proposition~\ref{prop:degrees} we evaluated $h_0$ at a single point $[1:1:0]$ of the line at infinity.
To locate all common zeros of $h_0$ and $h_1$ on this line, we now set $T=0$ in $M$ and keep $U$ and $V$ as indeterminates.

Setting $T=0$ in~\eqref{eq:g4-gamma}, we see that only the summands with $i=0$ survive.
The summation condition therefore becomes $2r=5e-j$.
In particular, if $j\not\equiv e\pmod2$, then $5e-j$ is odd, so there is no such integer $r$.
On the other hand, if $j=5e-2r$ for some $0\leq r\leq2e$, then the corresponding coefficient is precisely $s_r$.
Thus
\begin{equation}\label{eq:g4-constant-T}
 \gamma_{5e-2r}|_{T=0}=s_r\quad(0\leq r\leq2e),\qquad
 \gamma_j|_{T=0}=0\quad\text{if }j\not\equiv e\pmod2.
\end{equation}
In particular, the coefficients of $X^{5e-2r}$ and $X^{e+2r}$ correspond to $s_r$ and $s_{2e-r}$, respectively.
These coefficients occur at equal distances from opposite ends of the expansion of $G(z)^e$.
To compare them, we reverse the order of the coefficients.
The product of the two roots of $G$ is $Q$, so the substitution $z\mapsto Q/z$ interchanges the roots when $Q\neq0$.
Clearing the denominators gives an identity of polynomials that we can use for all $U,V$.

\begin{lemma}[{\cite[Lemma~4.2.1]{KudoG5}}]\label{lem:g4-s-sym}
For $0\leq r\leq e$, the identity $ s_{2e-r}=Q^{e-r}s_r$ holds in $k[U,V]$.
\end{lemma}

\begin{proof}
Since $G(z)=z^2-Sz+Q$, direct expansion gives
\[
 z^2G(Q/z)=Q^2-SQz+Qz^2=QG(z).
\]
Taking the $e$-th power and expanding both sides by~\eqref{eq:Gm}, we obtain
\[
 \sum_{r=0}^{2e}s_rQ^{2e-r}z^r
 =z^{2e}G(Q/z)^e=Q^eG(z)^e
 =Q^e\sum_{r=0}^{2e}s_{2e-r}z^r.
\]
Comparing the coefficients of $z^r$ yields $Q^{2e-r}s_r=Q^es_{2e-r}$.
For $0\leq r\leq e$, we have $2e-r=e+(e-r)$ with $e-r\geq0$, so this equality can be written as
\[
 Q^e\bigl(Q^{e-r}s_r-s_{2e-r}\bigr)=0
 \qquad\text{in }k[U,V].
\]
At this stage $U$ and $V$ are indeterminates.
Thus $Q^e=U^{2e}V^{2e}$ is a nonzero polynomial, and $k[U,V]$ is an integral domain.
It follows that $Q^{e-r}s_r-s_{2e-r}$ is the zero polynomial.
We may now evaluate this identity at any pair of elements of $k$, including pairs for which $Q=0$.
\end{proof}

Replacing $r$ by $2e-r$ in~\eqref{eq:g4-constant-T} gives
\[
 \gamma_{e+2r}|_{T=0}=\gamma_{5e-2(2e-r)}|_{T=0}=s_{2e-r}.
\]
Combining this with Lemma~\ref{lem:g4-s-sym}, we obtain
\begin{equation}\label{eq:infinity-sym}
 \gamma_{e+2r}|_{T=0}=Q^{e-r}s_r
 =Q^{e-r}\gamma_{5e-2r}|_{T=0}
 \qquad(0\leq r\leq e).
\end{equation}
We now apply~\eqref{eq:infinity-sym} with $r=\ell$ to determine the restriction of $M$ to the line at infinity.

\begin{lemma}\label{lem:HW_infinity}
The restriction of $M$ to the line at infinity $T=0$ is
\[
 M|_{T=0}=
 \begin{cases}
  s_\ell\begin{pmatrix}Q^\ell&0\\0&1\end{pmatrix}
    &\text{if }e=2\ell\ \bigl(i.e.,\ p\equiv1\pmod4\bigr),\\[10pt]
  s_\ell\begin{pmatrix}0&1\\Q^{\ell+1}&0\end{pmatrix}
    &\text{if }e=2\ell+1\ \bigl(i.e.,\ p\equiv3\pmod4\bigr).
 \end{cases}
\]
\end{lemma}
\begin{proof}
Suppose first that $e=2\ell$.
Since the indices $2p-1$ and $p-2$ of $b$ and $c$, respectively, are odd, whereas $e$ is even, it follows from~\eqref{eq:g4-constant-T} that $b|_{T=0}=c|_{T=0}=0$.
On the other hand, since $e+2\ell=2e=p-1$ and $5e-2\ell=4e=2p-2$, taking $r=\ell$ in~\eqref{eq:infinity-sym} gives $a|_{T=0}=Q^\ell s_\ell $ and $d|_{T=0}=s_\ell$.

Suppose next that $e=2\ell+1$.
Since the indices $p-1$ and $2p-2$ of $a$ and $d$, respectively, are even, whereas $e$ is odd, it follows from~\eqref{eq:g4-constant-T} that $a|_{T=0}=d|_{T=0}=0$.
Since $e+2\ell=2e-1=p-2$ and $5e-2\ell=4e+1=2p-1$, taking $r=\ell$ in~\eqref{eq:infinity-sym} gives $b|_{T=0}=s_\ell$ and $c|_{T=0}=Q^{\ell+1}s_\ell$.
This completes the proof.
\end{proof}

\subsection{A recurrence and the zeros of $s_r$}\label{subsec:g4-simple}

Lemma~\ref{lem:HW_infinity} reduces part of the analysis at infinity to determining how many zeros $s_\ell$ has on $\mathbb P^1(k)$ and with what multiplicities.
The computation of the intersection multiplicities at these points will also involve the coefficients adjacent to $s_\ell$ and $s_{2e-\ell}$ in~\eqref{eq:Gm}.
We therefore study consecutive coefficients for a general index $r$.

\begin{lemma}[{\cite[Lemma~4.2.2]{KudoG5}}]\label{lem:g4-adjacent}
The coefficients $s_0,\ldots,s_{2e}$ in~\eqref{eq:Gm} satisfy the three-term recurrence
\begin{equation}\label{eq:rec}
 (r+1)s_{r+1}-(r-e)Ss_r+rQs_{r-1}=0
 \qquad(0\leq r\leq2e).
\end{equation}
At any point with $Q\neq0$, no two consecutive coefficients among $s_0,\ldots,s_{2e}$ vanish simultaneously.
\end{lemma}

\begin{proof}
Differentiating $G(z)^e$ formally with respect to $z$ gives $(G(z)^e)'=eG(z)^{e-1}G'(z)$.
Multiplying by $G(z)$ allows us to express both sides in terms of the coefficients of $G(z)^e$ itself.
Indeed,
\[
 G(z)(G(z)^e)'=eG'(z)G(z)^e,
\]
so~\eqref{eq:Gm} gives
\[
 (z^2-Sz+Q)\sum_{j=0}^{2e-1}(2e-j)s_j z^{2e-j-1}
 =e(2z-S)\sum_{j=0}^{2e}s_j z^{2e-j}.
\]
On the left, multiplication by $z^2$, $-Sz$ and $Q$ contributes to the coefficient of $z^{2e-r}$ for $j=r+1,r,r-1$, respectively.
On the right the corresponding indices are $r+1$ and $r$.
Comparing coefficients and using the convention on out-of-range indices gives
\[
 (2e-r-1)s_{r+1}-(2e-r)Ss_r+(2e-r+1)Qs_{r-1}
 =2e s_{r+1}-eSs_r.
\]
Rearranging, we find
\[
 (r+1)s_{r+1}-(r-e)Ss_r-(2e-r+1)Qs_{r-1}=0.
\]
Since $2e+1=p$, we have $2e-r+1=-r$ in $k$, which proves~\eqref{eq:rec}.

Now fix a point with $Q\neq0$ and evaluate the coefficients there.
Since $G$ is monic, $s_0=1$.
If two consecutive coefficients vanish, we must therefore have $s_r=s_{r+1}=0$ for some $1\leq r\leq2e-1$.
By~\eqref{eq:rec}, we then have $rQs_{r-1}=0$.
Since $1\leq r\leq2e-1=p-2$ and $Q\neq0$, it follows that $s_{r-1}=0$.
Repeating this argument with the pair $s_{r-1},s_r$ and proceeding downwards, we obtain $s_0=0$, a contradiction.
\end{proof}

In particular, if $1\leq r\leq2e-1$, then
\begin{equation}\label{eq:g4-neighbors}
 Q\neq0,\quad s_r=0\quad\Longrightarrow\quad s_{r-1}s_{r+1}\neq0.
\end{equation}

We next count the zeros of $s_r$.
We record the following elementary fact about homogeneous polynomials in two variables, since we will also use it to study common components of plane curves.

\begin{lemma}[{\cite[Lemma~4.2.3]{KudoG5}}]\label{lem:binary-form}
Let $L(U,V)\in k[U,V]$ be a nonzero homogeneous polynomial of positive degree $N$.
Then $L$ has $N$ zeros on $\mathbb P^1(k)$, counted with multiplicity.
Moreover, $[u:v]$ is a zero of $L$ if and only if $vU-uV$ divides $L$.
\end{lemma}

\begin{proof}
Put $N'=\deg_U L(U,1)$.
Since $k$ is algebraically closed, we can factor $L(U,1)$ into linear factors and homogenize to obtain
\[
 L(U,V)=cV^{N-N'}\prod_{j=1}^{N'}(U-u_jV)
 \qquad(c\in k^\times,\ u_j\in k).
\]
The factor $V$ corresponds to the point $[1:0]$, and $U-u_jV$ corresponds to $[u_j:1]$.
The multiplicity of each point is the multiplicity of its linear factor.
This proves both assertions, including the case $N'=0$.
\end{proof}

\begin{lemma}[{\cite[Lemma~4.2.4]{KudoG5}}]\label{lem:s-simple}
For every $1\leq r\leq e$, the polynomial $s_r(U,V)$ has exactly $2r$ distinct zeros on $\mathbb P^1(k)$.
At each such zero we have $UV(U^2-V^2)\neq0$.
\end{lemma}

\begin{proof}
Fix $1\leq r\leq e$.
By~\eqref{eq:g4-s-explicit}, we have $s_r(1,0)=s_r(0,1)=(-1)^r\binom er\neq0$, where the last inequality follows from $r\leq e<p$.
Thus $UV\neq0$ at every zero of $s_r$.
In particular, $Q\neq0$ there, so Lemma~\ref{lem:g4-adjacent} shows that $s_{r-1}$ does not vanish at any zero of $s_r$.

To prove simplicity, we would like to express a derivative of $s_r$ in terms of this nonvanishing coefficient.
In~\eqref{eq:Gm}, the term involving $s_{r-1}$ has exponent $2e-r+1$ in $z$.
From $G(z)=(z-U^2)(z-V^2)$ we have
\[
 \frac{\partial G}{\partial U}=-2U(z-V^2),\qquad
 \frac{\partial G}{\partial V}=-2V(z-U^2),\qquad
 \frac{\partial G}{\partial z}=(z-V^2)+(z-U^2).
\]
Multiplying the first two derivatives by $V$ and $U$, respectively, gives the same factor $-2UV$ in front of the two summands of $\partial G/\partial z$.
Hence
\[
 V\frac{\partial G}{\partial U}+U\frac{\partial G}{\partial V}
 =-2UV\frac{\partial G}{\partial z}.
\]
Multiplying both sides by $eG(z)^{e-1}$ and using the chain rule, we obtain
\begin{equation}\label{eq:derivative}
 V\frac{\partial G^e}{\partial U}+U\frac{\partial G^e}{\partial V}
 =-2UV\frac{\partial G^e}{\partial z}.
\end{equation}
By~\eqref{eq:Gm}, the derivatives in this identity are
\begin{align*}
 \frac{\partial G^e}{\partial U}=\sum_{j=0}^{2e}\frac{\partial s_j}{\partial U}z^{2e-j},\quad
 \frac{\partial G^e}{\partial V}
 =\sum_{j=0}^{2e}\frac{\partial s_j}{\partial V}z^{2e-j},\quad
 \frac{\partial G^e}{\partial z}
 =\sum_{j=0}^{2e-1}(2e-j)s_jz^{2e-j-1}.
\end{align*}
Comparing the coefficients of $z^{2e-r}$ in~\eqref{eq:derivative} yields
\begin{equation}\label{eq:UVderivative}
 V\frac{\partial s_r}{\partial U}+U\frac{\partial s_r}{\partial V}
 =-2UV(2e-r+1)s_{r-1}=2rUVs_{r-1},
\end{equation}
where we have again used $2e+1=p=0$ in $k$.

At a zero of $s_r$, the right-hand side of~\eqref{eq:UVderivative} is nonzero, since $2r\leq2e=p-1$, $UV\neq0$ and $s_{r-1}\neq0$.
Thus the two partial derivatives of $s_r$ cannot vanish simultaneously there.
Since $s_r(1,0)\neq0$, every zero can be written as $[u:1]$.
Euler's identity for a homogeneous polynomial of degree $2r$ gives
\[
 u\frac{\partial s_r}{\partial U}(u,1)+\frac{\partial s_r}{\partial V}(u,1)
 =2rs_r(u,1)=0.
\]
If $\partial s_r/\partial U$ vanished at $(u,1)$, this equality would force $\partial s_r/\partial V$ to vanish there as well.
It follows that
\[
 \left.\frac{d}{dU}s_r(U,1)\right|_{U=u}
 =\frac{\partial s_r}{\partial U}(u,1)\neq0.
\]
Every root of $s_r(U,1)$ is therefore simple.
As $s_r(1,0)\neq0$, the polynomial $s_r(U,1)$ has degree $2r$.
Lemma~\ref{lem:binary-form} now gives exactly $2r$ distinct zeros on $\mathbb P^1(k)$.

Finally, if $U^2=V^2\neq0$, then
\[
 G(z)^e=(z-U^2)^{p-1}
 =\frac{(z-U^2)^p}{z-U^2}
 =\frac{z^p-(U^2)^p}{z-U^2}
 =\sum_{j=0}^{p-1}U^{2j}z^{p-1-j}.
\]
Since $2e=p-1$, comparison with~\eqref{eq:Gm} gives $s_r=U^{2r}\neq0$.
This excludes $U^2=V^2$ at a zero of $s_r$ and completes the proof.
\end{proof}

\begin{remark}\label{rem:iko}
At $T=0$ and $V=1$, putting $\beta=U^2$ gives the equation
\[
 Y^2=X(X^2-1)(X^2-\beta).
\]
For $p>3$ and $\beta\notin\{0,1\}$, this is the family studied by Ibukiyama--Katsura--Oort~\cite[Section~1.3, Class~(b)]{IKO}.
Write $h_{\mathrm{IKO}}$ for the polynomial in~\cite[Definition~1.7]{IKO}.
Since
\[
 \left\lfloor\frac p4\right\rfloor=\ell,\qquad
 \left\lfloor\frac{p+1}{4}\right\rfloor=e-\ell,\qquad
 \binom e{\ell-j}=\binom e{e-\ell+j},
\]
we obtain from~\eqref{eq:g4-s-explicit}
\[
 s_\ell(U,1)
 =(-1)^\ell\sum_{j=0}^{\ell}\binom ej\binom e{e-\ell+j}(U^2)^j
 =(-1)^\ell h_{\mathrm{IKO}}(U^2).
\]
Thus, for $r=\ell\geq1$, the simplicity assertion of Lemma~\ref{lem:s-simple} also follows from~\cite[Proposition~1.14]{IKO}.
Indeed, $s_\ell(0,1)\neq0$, and the derivative of $U^2$ is nonzero at every $U\neq0$.
When $p=3$, we have $\ell=0$ and $s_\ell=1$.
\end{remark}

Recall from Lemma~\ref{lem:HW_infinity} that the two entries of $M|_{T=0}$ that are not identically zero are $s_\ell$ and $Q^{e-\ell}s_\ell$.
Thus $s_\ell$ is a common factor of these two entries, and $M|_{T=0}$ vanishes precisely at the zeros of $s_\ell$.
By Lemma~\ref{lem:s-simple} for $\ell\geq1$ and the identity $s_0=1$ for $\ell=0$, there are exactly $2\ell$ such points on $\mathbb P^1(k)$, all with $Q\neq0$.
In Section~\ref{sec:plane} we use this description to determine all common zeros of $h_0$ and $h_1$ at infinity.


\section{Reduction to the intersection of two plane curves}\label{sec:plane}

We retain the notation of Section~\ref{sec:coeff}.
In particular, $p$ is an odd prime, $k=\overline{\mathbb F}_p$, $e=(p-1)/2$ and $\ell=\lfloor e/2\rfloor$.
We use $[U:V:T]$ as homogeneous coordinates on $\mathbb P^2$.
Recall that $M$ and the three forms $h_0,h_1,h_2$ are defined in~\eqref{eq:g4-M-def} and~\eqref{eq:g4-h-def}, respectively.
For homogeneous polynomials in $U,V,T$, we write $V(\cdots)$ for their common zero set in $\mathbb P^2(k)$.

\subsection{Strategy of the proof}\label{subsec:g4-strategy}

The model in~\eqref{eq:C1_transformed} is obtained by setting $T=1$.
We are therefore interested in the set
\begin{equation}\label{eq:g4-affine-set}
 \mathcal S:=V(h_0,h_1,h_2)\smallsetminus V(T).
\end{equation}
At a point of $\mathcal S$, the coefficient matrix satisfies $MM^{(p)}=0$ by~\eqref{eq:g4-matrix-criterion}.
To interpret this equality as a criterion for supersingularity, we must first know that the five roots $1,U,-U,V,-V$ are distinct after normalizing $T=1$.
A useful feature of our family is that the three equations themselves force these roots to be distinct.

\begin{proposition}\label{prop:g4-affine-reduction}
For every $[U:V:1]\in\mathcal S$, the polynomial
\[
 F(X)=(X-1)(X^2-U^2)(X^2-V^2)
\]
is square-free, and $Y^2=F(X)$ defines a supersingular curve of genus $2$.
Consequently, for $\lambda,\mu$ given by~\eqref{eq:g4-inverse-parameters}, the curve $H_{\lambda,\mu}$ satisfies all the assertions of Theorem~\ref{thm:main}.
\end{proposition}

We prove Proposition~\ref{prop:g4-affine-reduction} in Section~\ref{sec:separable} below.
The proof of square-freeness uses only the coefficient identities and the special form of the five roots.
The remaining task is therefore to prove that $\mathcal S\neq\emptyset$.
Every point counted in $\mathcal S$ already gives a nonsingular member of the family.

For a different family, Kudo--Harashita--Senda also separate the question of nonsingularity from that of existence (see~\cite[Section~3 and Propositions~5.6 and~5.7]{kudo2020existence}).
In our family the restriction to $T\neq0$ is essential, as we will see after Proposition~\ref{prop:common-zeros-infinity}.

To apply B\'ezout's theorem in the projective plane, we temporarily omit the equation $h_2=0$ and intersect the two curves $h_0=0$ and $h_1=0$.
Put
\begin{equation}\label{eq:g4-three-sets}
 Z:=V(h_0,h_1),\qquad Z_\infty:=Z\cap V(T),\qquad
 E:=\{P\in Z\mid h_2(P)\neq0\}.
\end{equation}
There are two reasons why a point of $Z$ might fail to give a point of $\mathcal S$.
It may lie on the line at infinity $T=0$, or it may fail to satisfy the omitted equation $h_2=0$.
We call the points of $E$ \emph{extraneous solutions}.
We have defined $E$ on the whole projective plane.
Proposition~\ref{prop:common-zeros-infinity} will show that no point of $E$ lies at infinity, so these two sets $Z_{\infty}$ and $E$ can be removed without counting any point twice.

By Proposition~\ref{prop:degrees}, the two curves $h_0=0$ and $h_1=0$ have degrees $4e$ and $pe$.
If they have no common component, their total intersection multiplicity is therefore $4pe^2$.
Write $I_P(h_0,h_1)$ for their intersection multiplicity at a point $P$, as defined in Section~\ref{subsec:g4-intersection}.
The following proposition explains why the local calculations at infinity will also suffice to justify the use of B\'ezout's theorem.

\begin{proposition}\label{prop:finite-test}
Suppose that $I_P(h_0,h_1)$ is finite for every $P\in Z_\infty$.
Then $h_0$ and $h_1$ have no common component, $Z$ is finite, and
\begin{equation}\label{eq:affine-intersection-balance}
 \sum_{P\in\mathcal S} I_P(h_0,h_1)
 =4pe^2
 -\sum_{P\in Z_\infty} I_P(h_0,h_1)
 -\sum_{P\in E} I_P(h_0,h_1).
\end{equation}
\end{proposition}

We prove Proposition~\ref{prop:finite-test} in Section~\ref{subsec:g4-intersection} below.
Our goal is to show that the right-hand side of \eqref{eq:affine-intersection-balance} is positive.
The number of distinct points of $Z_\infty$ alone does not determine the first sum to be subtracted, since a single point may contribute with multiplicity greater than one.

In Sections~\laterref{sec:zs}{5} and~\laterref{sec:axes}{6} we compute the intersection multiplicity at each point of $Z_\infty$.
These computations establish the finiteness required in Proposition~\ref{prop:finite-test} and give the exact contribution at infinity.
For $E$, an upper bound suffices.
The key observation, proved in Lemma~\ref{lem:extra-points}, is that $b$ and $d$ both vanish at every point of $E$.
Their degrees are only $e-1$ and $e$, respectively.
In Section~\laterref{sec:affine}{7} we will show that $I_P(h_0,h_1)=(p-1)I_P(b,d)$ at these points.
For $e>1$, we can then bound the contribution of $E$ by extending the sum of $I_P(b,d)$ to all of $V(b,d)$ and applying B\'ezout's theorem a second time.
When $e=1$ (i.e., $p=3$), we have $b=\gamma_5=1$, so $E$ is empty.

More precisely, the bounds we will use are
\[
 \sum_{P\in Z_\infty} I_P(h_0,h_1)\leq10e^2,\qquad
 \sum_{P\in E} I_P(h_0,h_1)\leq(p-1)e(e-1).
\]
Since $p=2e+1$, these bounds will give
\[
 \sum_{P\in\mathcal S} I_P(h_0,h_1)
 \geq 4pe^2-10e^2-(p-1)e(e-1)
 =2e^2(3e-2)>0.
\]
If $\mathcal S$ were empty, the sum on the left would be zero.
Thus this estimate will prove the existence of a point of $\mathcal S$, which is all we need by Proposition~\ref{prop:g4-affine-reduction}.

\subsection{Square-freeness at affine common zeros}\label{sec:separable}

Throughout this subsection we set $T=1$.
In particular,
\[
 F(X)=(X-1)(X^2-U^2)(X^2-V^2),\qquad
 F(X)^e=\sum_{j=0}^{5e}\gamma_jX^j.
\]
We first work entirely with the coefficients of $F(X)^e$.
They are defined even when $F(X)$ has a multiple root.

\medskip
\noindent\textbf{The obstruction from a double root.}
By a double root we mean a root of multiplicity exactly two.
\revision{The following lemma is the degree-five case of \cite[Lemma~3.2.2]{KudoG5}; compare the argument in the proof of \cite[Proposition~5.6]{kudo2020existence}.}

\begin{lemma}\label{lem:g4-exact-double}
If $F(X)$ has a double root, then $h_0,h_1,h_2$ cannot vanish
simultaneously.
\end{lemma}

\begin{proof}
Suppose that $h_0=h_1=h_2=0$.
By~\eqref{eq:g4-matrix-criterion}, we have $MM^{(p)}=0$.
Let $\rho$ be a double root of $F(X)$ and let $M'$ be the matrix defined by~\eqref{eq:g4-M-def} with $F(X+\rho)$ in place of $F(X)$.
Taking $u=1$ and $v=\rho$ in the transformation formula of~\cite[Lemma~2.4]{kudo2020existence}, we obtain
\[
 M'=P^{-1}MP^{(p)},\qquad
 P=\begin{pmatrix}1&0\\ \rho&1\end{pmatrix}.
\]
Indeed, the coefficient calculation in the proof of that lemma requires only the degree bound $\deg(F(X)^e)=5e\leq3(p-1)$ and the binomial identity~\cite[(17)]{kudo2020existence}.
It applies even when $F$ has multiple roots and also when $p=3$.
Consequently,
\[
 M'(M')^{(p)}=P^{-1}MM^{(p)}P^{(p^2)}=0.
\]

On the other hand, writing $F(X)=(X-\rho)^2R(X)$ with $R(\rho)\neq0$, we have
\[
 F(X+\rho)^e=X^{p-1}R(X+\rho)^e.
\]
Thus the coefficients of $X^{p-1}$ and $X^{p-2}$ are $R(\rho)^e$ and $0$, respectively, so
\[
 M'=\begin{pmatrix}R(\rho)^e&*\\0&*\end{pmatrix}.
\]
Hence the $(1,1)$-entry of $M'(M')^{(p)}$ is $R(\rho)^{e(p+1)}\neq0$, a contradiction.
\end{proof}

The preceding lemma excludes roots of multiplicity exactly two.
To exclude roots of higher multiplicity, we now use the specific form of the quintic in our family.

\begin{proof}[Proof of Proposition~\ref{prop:g4-affine-reduction}]
Let $[U:V:1]\in\mathcal S$.
By Lemma~\ref{lem:g4-exact-double}, $F(X)$ has no double root.
Its roots, listed with multiplicity, are
\[
 1,\quad U,\quad -U,\quad V,\quad -V.
\]

First suppose that $U=0$.
Recall from~\eqref{eq:g4-axis-values} that $h_2(0,V,1)=V^{2ep}$ and $ h_1(0,0,1)=(-1)^{ep}$.
Thus $h_2=0$ forces $V=0$, in which case $h_1\neq0$, a contradiction.
By symmetry in $U,V$, we conclude that $UV\neq0$.

Next suppose that $U^2=V^2$.
Then we have $F(X)=(X-1)(X-U)^2(X+U)^2$.
Since $p$ is odd and $U\neq0$, the roots $U$ and $-U$ are distinct.
At least one of them differs from $1$ and is therefore a double root.
In particular, even in the case $U^2=V^2=1$, where $1$ is a triple root, the factorization $F(X)=(X-1)^3(X+1)^2$ gives a double root at $-1$.
This contradiction shows that $U^2\neq V^2$.

The four roots $U,-U,V,-V$ are now pairwise distinct.
If $U^2=1$ or $V^2=1$, exactly one of them equals $1$.
Together with the factor $X-1$, this would give a double root at $1$.
Consequently,
\begin{equation}\label{eq:g4-good-parameters}
 UV(U^2-V^2)(U^2-1)(V^2-1)\neq0.
\end{equation}
Thus $F(X)$ is square-free, and $Y^2=F(X)$ defines a hyperelliptic curve of genus $2$.

Since $h_0=h_1=h_2=0$, we have $MM^{(p)}=0$ by~\eqref{eq:g4-matrix-criterion}.
Hence the curve is supersingular by the criterion in Section~\ref{subsec:g4-criterion}.
The remaining assertion follows from Lemmas~\ref{lem:mobius} and~\ref{lem:g4-jacobians}.
\end{proof}

\begin{remark}
The specific form of $F(X)$ is essential for deducing square-freeness from the three equations $h_0=h_1=h_2=0$.
For instance, if $p=3$ and $F(X)=X^5$, then $e=1$ and $(a,b,c,d)=(0,1,0,0)$.
All three equations hold although $F(X)$ has a root of multiplicity five.
This quintic cannot occur in our affine family, since $1$ is always a root.
\end{remark}

\subsection{Extraneous solutions and points at infinity}\label{subsec:g4-extraneous}

We return to the homogeneous coordinates $[U:V:T]$ and the three sets in~\eqref{eq:g4-three-sets}.
By the definition of $E$,
\[
 Z=V(h_0,h_1,h_2)\sqcup E.
\]
To determine the part of $Z$ at infinity and to bound the contribution of $E$ later, we first characterize $E$ in terms of the second column of $M$.

\begin{lemma}\label{lem:extra-points}
We have
\begin{equation}\label{eq:extra-points}
 E=V(b,d)\smallsetminus V(a)
 =\{P\in\mathbb P^2(k)\mid b(P)=d(P)=0,\ a(P)\neq0\}.
\end{equation}
\end{lemma}

\begin{proof}
The identities in~\cite[(15) and~(16)]{kudo2020existence} follow from the relation $ad=bc$ alone and hence hold in the quotient ring $k[U,V,T]/(h_0)$.
In our notation, they read
\begin{equation}\label{eq:khs-infinity-relations}
 a^{p-1}h_1=b^{p-1}h_2,\qquad
 c^{p-1}h_1=d^{p-1}h_2.
\end{equation}
At a point of $E$, we have $h_0=h_1=0$ and $h_2\neq0$.
Thus~\eqref{eq:khs-infinity-relations} implies $b=d=0$.
Conversely, if $b=d=0$, then $h_0=h_1=0$ and $h_2=a^p$.
Hence such a point belongs to $E$ if and only if $a\neq0$.
\end{proof}

On the line $T=0$, Lemma~\ref{lem:HW_infinity} expresses the two entries of $M$ that are not identically zero as $s_\ell$ and $Q^{e-\ell}s_\ell$.
We therefore distinguish the zeros of $s_\ell$ on this line by putting
\[
 Z_s:=V(s_\ell,T).
\]

\begin{proposition}\label{prop:common-zeros-infinity}
No extraneous solution lies on the line at infinity.
More precisely, as sets,
\[
 E\cap V(T)=\emptyset,\qquad
 Z_\infty=V(h_0,h_1,h_2,T).
\]
The points of $Z_\infty$ are given as follows.
\begin{enumerate}[label=\textup{(\arabic*)}]
 \item If $e=2\ell$ (i.e., $p\equiv1\pmod4$), then
 \[
  Z_\infty=Z_s,\qquad \#Z_\infty=e.
 \]
 \item If $e=2\ell+1$ (i.e., $p\equiv3\pmod4$), then
 \[
  Z_\infty=Z_s\sqcup\{[0:1:0],[1:0:0]\},\qquad \#Z_\infty=e+1.
 \]
\end{enumerate}
\end{proposition}

\begin{proof}
By Lemma~\ref{lem:HW_infinity}, on the line $T=0$ one of $b,d$ is identically zero and the other is $s_\ell$.
Thus $b=d=0$ on this line if and only if $s_\ell=0$.
At every such point the entire matrix vanishes by the same lemma.
In particular,
\[
 V(b,d,T)=Z_s\subseteq V(a).
\]
It follows from~\eqref{eq:extra-points} that
\[
 E\cap V(T)=V(b,d,T)\smallsetminus V(a)=\emptyset.
\]
Consequently, every point of $Z_\infty$ also satisfies $h_2=0$.

We next count the points of $Z_s$.
For this, we identify the line at infinity with $\mathbb P^1(k)$ by $[U:V:0]\mapsto[U:V]$.
If $\ell\geq1$, then $1\leq\ell\leq e$, so
Lemma~\ref{lem:s-simple} applies with $r=\ell$.
It gives $2\ell$ distinct zeros of $s_\ell$, none of which has $UV=0$.
If $\ell=0$, then $s_\ell=s_0=1$ and $Z_s$ is empty.
In either case,
\[
 \#Z_s=2\ell,\qquad Z_s\cap V(Q,T)=\emptyset.
\]

Suppose first that $e=2\ell$.
By Lemma~\ref{lem:HW_infinity}, on $T=0$ we have $(a,b,c,d)=(Q^\ell s_\ell,0,0,s_\ell)$.
Substituting into~\eqref{eq:g4-h-def} gives
\[
 h_0|_{T=0}=(Q^{\ell}s_{\ell})s_{\ell}-0\cdot 0=Q^\ell s_\ell^2,\qquad h_1|_{T=0}=(Q^{\ell}s_{\ell})\cdot0^{p-1}+s_{\ell}^p=s_\ell^p.
\]
Thus $h_1=0$ forces $s_\ell=0$, which also makes $h_0$ vanish.
Hence $Z_\infty=Z_s$ and $\#Z_\infty=2\ell=e$.

Suppose next that $e=2\ell+1$.
Now $(a,b,c,d)=(0,s_\ell,Q^{\ell+1}s_\ell,0)$ on $T=0$, so
\[
 h_0|_{T=0} = 0\cdot 0 - s_{\ell} (Q^{\ell+1}s_{\ell})=-Q^{\ell+1}s_\ell^2,\qquad h_1|_{T=0}= 0\cdot s_{\ell}^{p-1}+0^p= 0.
\]
Thus the common zeros on this line are exactly the zeros of $s_\ell$ together with those of $Q$.
By $Q=U^2V^2$, we have $V(Q,T)=\{[0:1:0],[1:0:0]\}$.
Since $Z_s\cap V(Q,T)=\emptyset$ as shown above, we obtain $Z_\infty=Z_s\sqcup V(Q,T)$ and $\#Z_\infty=2\ell+2=e+1$.
\end{proof}

The restriction to the affine chart in Proposition~\ref{prop:g4-affine-reduction} is essential.
For example, if $e=2\ell+1$ (i.e., $p\equiv3\pmod4$), the point $[0:1:0]$ satisfies all three equations by Proposition~\ref{prop:common-zeros-infinity}, but the specialized quintic $X^3(X^2-1)$ has a triple root at $0$.

We can now separate the three types of intersection points.
The common zeros of the three forms $h_0,h_1,h_2$ are precisely the points of $Z_\infty$ and $\mathcal S$, according as $T=0$ or $T\neq0$.
Combining this with the definition of $E$ gives the disjoint union
\begin{equation}\label{eq:disjoint-intersection-points}
 Z=Z_\infty\sqcup E\sqcup\mathcal S.
\end{equation}
In particular, at every $P\in E$ we may set $T=1$.
Both $h_2(P)$ and $a(P)$ are nonzero by the definition of $E$ and~\eqref{eq:extra-points}, respectively.
Thus $h_2$ and $a$ are units in the local ring at the point $P$.
This is why the first identity in~\eqref{eq:khs-infinity-relations} will allow us to replace $h_1$ by $b^{p-1}$ modulo $h_0$, up to a unit, when we compare $I_P(h_0,h_1)$ and $I_P(b,d)$ in Section~\laterref{sec:affine}{7} below.

\subsection{Intersection multiplicities and common components}\label{subsec:g4-intersection}

Let $P\in\mathbb P^2(k)$.
We write $A=\mathcal O_{\mathbb P^2,P}$ for the local ring of $\mathbb P^2$ at $P$, consisting of the rational functions on $\mathbb P^2$ that are regular at $P$.
For example, if $P=[u:1:0]$, then on the chart $V=1$ we have
\[
 A=k[U,T]_{(U-u,T)}.
\]
Let $f,g$ be nonzero homogeneous polynomials in $U,V,T$.
On an affine chart containing $P$, we use the same letters for their dehomogenizations.
Following~\cite[Section~5.1, p.~54]{Fulton}, we define
\[
 I_P(f,g):=\dim_k\bigl(A/(f,g)A\bigr),
\]
allowing the value $+\infty$ if the quotient is infinite-dimensional.
Changing the affine chart multiplies the local equations by units and hence leaves the ideal unchanged.
More generally, we can replace $f,g$ by any pair of generators of the same ideal in $A$ without changing $I_P(f,g)$.
If $P$ is a common zero, the quotient maps onto the residue field $k$ and hence $I_P(f,g)\geq1$.

For later use, we record two ways to compute intersection multiplicities.

\begin{lemma}\label{lem:intersection-facts}
Choose affine coordinates with origin $P$, and let $f,g,h$ be nonzero polynomials in these coordinates.
\begin{enumerate}[label=\textup{(\arabic*)}]
 \item If $I_P(f,g)$ and $I_P(f,h)$ are finite, then
 \[
  I_P(f,gh)=I_P(f,g)+I_P(f,h).
 \]
 \item Suppose that $f$ and $g$ vanish at $P$.
 Let $r$ and $s$ be the least total degrees of the monomials occurring in $f$ and $g$, respectively.
 If the homogeneous part of degree $r$ of $f$ and the homogeneous part of degree $s$ of $g$ have no common linear factor, then
 \[
  I_P(f,g)=rs.
 \]
\end{enumerate}
\end{lemma}

\begin{proof}
Part~\textup{(1)} is the additivity of intersection multiplicity with respect to products~\cite[Section~3.3, Theorem~3, property~(6)]{Fulton}.
For part~\textup{(2)}, the linear factors of the lowest-degree homogeneous parts define the tangent lines to the two curves at $P$.
The hypothesis says that the curves have no common tangent at $P$, so equality holds in the intersection multiplicity bound of~\cite[Section~3.3, Theorem~3, property~(5)]{Fulton}.
\end{proof}

\begin{proof}[Proof of Proposition~\ref{prop:finite-test}]
Suppose that $h_0$ and $h_1$ have a common irreducible homogeneous factor $D$ of positive degree.
Since $D$ divides $h_0$, we have $D(1,1,0)\neq0$ by~\eqref{eq:g4-h0-at-infinity}.
Thus $D(U,V,0)$ is a nonzero homogeneous polynomial of positive degree.
By Lemma~\ref{lem:binary-form}, it has a zero $[u:v]\in\mathbb P^1(k)$.
Hence $P=[u:v:0]$ belongs to $Z_\infty$.

The common component $V(D)$ passes through $P$, so $I_P(h_0,h_1)=+\infty$ by~\cite[Section~3.3, Theorem~3, property~(1), and Section~5.1, p.~54]{Fulton}.
This contradicts the hypothesis.

Thus $h_0$ and $h_1$ have no common component.
It follows that $Z$ is finite~\cite[Problem~5.7]{Fulton} and, by the same local criterion, $I_P(h_0,h_1)<\infty$ for every $P\in Z$.
By B\'ezout's theorem~\cite[Section~5.3]{Fulton} and Proposition~\ref{prop:degrees}, we obtain
\[
 \sum_{P\in Z} I_P(h_0,h_1)
 =\deg h_0\cdot\deg h_1=(4e)(pe)=4pe^2.
\]
Splitting the sum according to~\eqref{eq:disjoint-intersection-points} gives~\eqref{eq:affine-intersection-balance}.
\end{proof}

We next compute $I_P(h_0,h_1)$ for $P\in Z_s$.
The two additional points in the case $e=2\ell+1$ (i.e., $p\equiv3\pmod4$) will be treated in Section~\laterref{sec:axes}{6} below.

\section{Intersection multiplicities at the points of $Z_s$}\label{sec:zs}

We retain the notation of Sections~\ref{sec:coeff} and~\ref{sec:plane}.
Recall from Proposition~\ref{prop:common-zeros-infinity} that $Z_s=V(s_\ell,T)$ consists of $2\ell$ distinct points on the line at infinity, where $e=(p-1)/2$ and $\ell=\lfloor e/2\rfloor$.
We now determine the contribution of each of these points to the sum over $Z_\infty$ in~\eqref{eq:affine-intersection-balance}.

\subsection{The local equations and the linear terms in $T$}\label{subsec:g4-zs-local}

If $p=3$, then $\ell=0$ and $s_\ell=s_0=1$, so $Z_s$ is empty.
For the rest of this section, suppose that $Z_s\neq\emptyset$ and fix $P\in Z_s$. In particular, $\ell\geq1$ and $p\geq5$.
By Lemma~\ref{lem:s-simple}, both $U$ and $V$ are nonzero at $P$.
We may therefore write $P=[u:1:0]$ with $u\neq0$.
On the chart $V\neq0$, we write each point as $[U:1:T]$ and use the same letters for the dehomogenizations of the forms in Sections~\ref{sec:coeff} and~\ref{sec:plane}.
In particular, we abbreviate $s_r(U,1)$ to $s_r$ and have $Q=U^2$.
As in Section~\ref{subsec:g4-intersection}, put
\[
 A=\mathcal O_{\mathbb P^2,P}=k[U,T]_{(U-u,T)}.
\]
An element of $A$ is a unit if and only if its value at $P$ is nonzero.
Recall that $I_P(f,g)=\dim_k A/(f,g)A$.

The two equations whose intersection multiplicity we seek are $h_0=ad-bc=0$ and $h_1=ab^{p-1}+d^p=0$.
The following proposition gives both the local ideal that we will use for the calculation and the resulting intersection multiplicity.

\begin{proposition}\label{prop:g4-mult-h1}\label{lem:g4-mult-h1}
For every $P=[u:1:0]\in Z_s$, we have
\begin{equation}\label{eq:g4-zs-ideal}
 (h_0,h_1)A=(h_0,ab^{p-1})A.
\end{equation}
Moreover,
\[
 I_P(h_0,h_1)=
 \begin{cases}
  2(p+1)&\text{if }e=2\ell\ \bigl(p\equiv1\pmod4\bigr),\\
  2(2p-1)&\text{if }e=2\ell+1\ \bigl(p\equiv3\pmod4\bigr).
 \end{cases}
\]
\end{proposition}

To see why~\eqref{eq:g4-zs-ideal} is useful, consider the first term of $h_1$.
Provided that $I_P(h_0,a)$ and $I_P(h_0,b)$ are finite, repeated application of Lemma~\ref{lem:intersection-facts}\textup{(1)} gives
\begin{equation}\label{eq:g4-11-product}
 I_P(h_0,ab^{p-1})=I_P(h_0,a)+(p-1)I_P(h_0,b).
\end{equation}
This additivity applies to products.
It gives no formula for the effect of adding $d^p$.
We will first compute the two multiplicities on the right of \eqref{eq:g4-11-product} and then prove~\eqref{eq:g4-zs-ideal} in Section~\ref{subsec:g4-zs-power} below.

\medskip
\noindent\textbf{Why we examine the linear terms in $T$.}
By Lemma~\ref{lem:HW_infinity} and the proof of Proposition~\ref{prop:common-zeros-infinity}, we have
\begin{equation}\label{eq:g4-zs-restriction}
 \left.(a,b,h_0)\right|_{T=0}=
 \begin{cases}
  (U^{2\ell}s_\ell,0,U^{2\ell}s_\ell^2)
     &\text{if }e=2\ell\ \bigl(i.e.,\ p\equiv1\pmod4\bigr),\\
  (0,s_\ell,-U^{2\ell+2}s_\ell^2)
     &\text{if }e=2\ell+1\ \bigl(i.e.,\ p\equiv3\pmod4\bigr).
 \end{cases}
\end{equation}
Since $u\neq0$ is a simple root of $s_\ell(U,1)$ by Lemma~\ref{lem:s-simple}, we already know that $u$ is a root of multiplicity exactly two of $h_0(U,1,0)$ in both cases.

Suppose first that $e=2\ell$.
If $(b)A = (T)A$, then
\[
 (h_0,b)A=(h_0,T)A=\bigl(h_0(U,1,0),T\bigr)A.
\]
The last equality holds because $h_0(U,1,T)-h_0(U,1,0)$ is divisible by $T$.
We could then use the double root just found to compute $I_P(h_0,b)$.

The identity $b(U,1,0)=0$ in $k[U]$ shows that $T$ divides $b$, so that $(b)A\subseteq (T)A$.
To obtain the reverse inclusion $(T)A\subseteq(b)A$, it suffices to show that $b/T$ is a unit in $A$, for then $T=(b/T)^{-1}b$.
Writing
\[
 b=b_1(U)T+b_2(U)T^2+\cdots,\qquad
 \frac bT=b_1(U)+b_2(U)T+\cdots,
\]
we see that $(b/T)(P)=b_1(u)$.
Thus we need only check that the coefficient $b_1(U)$ of $T$ in $b$ is nonzero at $U=u$.
If $e=2\ell+1$, it is $a$ that vanishes identically on $T=0$, and we examine the coefficient of $T$ in $a$ for the same reason.

We record the two nonvanishing coefficients that will also be needed in Section~\ref{subsec:g4-zs-four}.
Since $P=[u:1:0]\in Z_s$, Lemma~\ref{lem:g4-s-sym} gives
\[
 s_\ell(u,1)=0,\qquad
 s_{2e-\ell}(u,1)=u^{2(e-\ell)}s_\ell(u,1)=0.
\]
As $Q(u,1)=u^2\neq0$, Lemma~\ref{lem:g4-adjacent} shows that the coefficient immediately preceding each of these two coefficients in the sequence $s_0,\ldots,s_{2e}$ is nonzero at $(u,1)$.
In other words, by~\eqref{eq:g4-neighbors},
\begin{equation}\label{eq:g4-mult-nonzero}
 s_{\ell-1}(u,1)\neq0,\qquad s_{2e-\ell-1}(u,1)\neq0.
\end{equation}

\begin{lemma}\label{lem:g4-mult-unit}
In the local ring $A$ the following assertions hold.
\begin{enumerate}[label=\textup{(\arabic*)}]
 \item If $e=2\ell$ (i.e., $p\equiv1\pmod4$), then $b/T$ is a unit and $(b)A=(T)A$.
 \item If $e=2\ell+1$ (i.e., $p\equiv3\pmod4$), then $a/T$ is a unit and $(a)A=(T)A$.
\end{enumerate}
\end{lemma}

\begin{proof}
Recall from~\eqref{eq:g4-M-def} that $a=\gamma_{2e}$ and $b=\gamma_{4e+1}$.
After setting $V=1$, the coefficient formula~\eqref{eq:g4-gamma} reads
\begin{equation}\label{eq:g4-zs-gamma}
 \gamma_j(U,1,T)=
 \sum_{\substack{i+2r=5e-j\\0\leq i\leq e,\ 0\leq r\leq2e}}
 \binom ei(-T)^i s_r(U,1).
\end{equation}
Since $s_r(U,1)$ is independent of $T$, only $i=1$ can contribute to the linear term. We therefore look for $r$ with $1+2r=5e-j$.

\noindent\textup{(1)} Suppose that $e=2\ell$.
For $b$ we have $j=4e+1$, so
\[
 1+2r=5e-(4e+1)=e-1=2\ell-1.
\]
Thus $r=\ell-1$, and the coefficient of $T$ gives
\[
 \left(\frac bT\right)(P)=-e s_{\ell-1}(u,1)\neq0.
\]

\noindent\textup{(2)} Suppose that $e=2\ell+1$.
For $a$ we have $j=2e$, so
\[
 1+2r=5e-2e=3e,\qquad
 r=\frac{3e-1}{2}=3\ell+1=2e-\ell-1.
\]
Consequently,
\[
 \left(\frac aT\right)(P)=-e s_{2e-\ell-1}(u,1)\neq0.
\]
Both nonvanishing assertions follow from~\eqref{eq:g4-mult-nonzero} and $1\leq e<p$.
Hence the indicated quotients are units in $A$, giving the asserted equalities of ideals.
\end{proof}

\subsection{Intersection with $T=0$ and multiplicities of roots}\label{subsec:g4-zs-line}

By Lemma~\ref{lem:g4-mult-unit}, we have
\[
 \begin{aligned}
  (h_0,b)A&=(h_0,T)A
     &&\text{if }e=2\ell\ \bigl(i.e.,\ p\equiv1\pmod4\bigr),\\
  (h_0,a)A&=(h_0,T)A
     &&\text{if }e=2\ell+1\ \bigl(i.e.,\ p\equiv3\pmod4\bigr).
 \end{aligned}
\]
Thus in either case we first need to compute the dimension of $A/(h_0,T)A$ over $k$.
In this quotient we set $T=0$ while keeping $U$ as a variable.
The following lemma explains how the multiplicity of $u$ as a root of the resulting polynomial $h_0(U,1,0)$ gives this dimension.
We include the formula for powers of $T$ for use in Section~\ref{subsec:g4-zs-four} below.

\begin{lemma}\label{lem:g4-mult-line}
Let $f\in k[U,T]$ satisfy $f(u,0)=0$, and suppose that $f(U,0)$ is a nonzero polynomial.
If $u$ is a root of multiplicity $\nu$ of $f(U,0)$, then
\[
 I_P(f,T)=\nu,\qquad I_P(f,T^N)=N\nu
 \quad\text{for every positive integer }N.
\]
\end{lemma}

\begin{proof}
Consider the homomorphism given by setting $T=0$,
\[
 A\longrightarrow k[U]_{(U-u)},\qquad
 \frac{g(U,T)}{h(U,T)}\longmapsto\frac{g(U,0)}{h(U,0)}.
\]
Since $h(u,0)\neq0$ for every denominator in $A$, the denominator on the right is nonzero at $U=u$.
The map is surjective, since every element of the target is the image of a fraction independent of $T$.
The image is zero if and only if $g(U,0)$ is the zero polynomial, or equivalently, $T$ divides $g(U,T)$.
Thus the kernel is $TA$, and we obtain $A/TA\cong k[U]_{(U-u)}$.
Under this isomorphism the class of $f$ corresponds to $f(U,0)$, so
\[
 A/(f,T)\cong k[U]_{(U-u)}/\bigl(f(U,0)\bigr).
\]

By the hypothesis on the multiplicity of $u$, we may write
\[
 f(U,0)=(U-u)^\nu v(U),\qquad v(u)\neq0.
\]
Since $v(U)$ is a unit in $k[U]_{(U-u)}$, we have
\[
 A/(f,T)A
 \cong k[U]_{(U-u)}/\bigl((U-u)^\nu\bigr)
 \cong k[U]/\bigl((U-u)^\nu\bigr).
\]
For the last isomorphism, observe that the ring on the right is already local.
Indeed, the class of $U-u$ is nilpotent and hence lies in every maximal ideal.
The ideal it generates is itself maximal, since the quotient by it is $k$.
It is therefore the unique maximal ideal.
Since localization commutes with passage to a quotient, the middle ring is obtained by localizing the ring on the right at this unique maximal ideal.
All elements outside it are already units, so this localization leaves the ring unchanged.

Division by $(U-u)^\nu$ gives a unique remainder of degree less than $\nu$ in $U-u$.
Thus the classes of
\[
 1,\ U-u,\ \ldots,\ (U-u)^{\nu-1}
\]
form a basis over $k$, and $I_P(f,T)=\dim_k A/(f,T)A=\nu$.
Applying Lemma~\ref{lem:intersection-facts}\textup{(1)} repeatedly to the product of $N$ copies of $T$ gives $I_P(f,T^N)=NI_P(f,T)=N\nu$.
\end{proof}

In particular, when $\nu=2$, the class of $U-u$ in $A/(f,T)A$ is nonzero although its square is zero.
The classes of $1$ and $U-u$ account for the two dimensions of this quotient.

We now apply Lemma~\ref{lem:g4-mult-line} to $h_0$.
By~\eqref{eq:g4-zs-restriction}, exactly one of $a,b$ restricts to a nonzero polynomial on $T=0$.
We also compute its intersection multiplicity with this line, since the next subsection will require the formula for $T^N$.

\begin{lemma}\label{lem:g4-mult-two}
For every $P=[u:1:0]\in Z_s$, we have $I_P(h_0,T)=2$.
Moreover, the following assertions hold.
\begin{enumerate}[label=\textup{(\arabic*)}]
 \item If $e=2\ell$ (i.e., $p\equiv1\pmod4$), then
 \[
  I_P(h_0,b)=2,\qquad I_P(a,T)=1.
 \]
 \item If $e=2\ell+1$ (i.e., $p\equiv3\pmod4$), then
 \[
  I_P(h_0,a)=2,\qquad I_P(b,T)=1.
 \]
\end{enumerate}
\end{lemma}

\begin{proof}
Since $P=[u:1:0]\in Z_s$, Lemma~\ref{lem:s-simple} gives $u\neq0$ and
\[
 s_\ell(U,1)=(U-u)v(U),\qquad v(u)\neq0
\]
for some $v(U)\in k[U]$.

\noindent\textup{(1)} Suppose that $e=2\ell$.
Substituting this factorization into~\eqref{eq:g4-zs-restriction} gives
\[
 \begin{aligned}
  h_0(U,1,0)&=U^{2\ell}s_\ell(U,1)^2=(U-u)^2 U^{2\ell}v(U)^2,\\
  a(U,1,0)&=U^{2\ell}s_\ell(U,1)=(U-u)U^{2\ell}v(U).
 \end{aligned}
\]
Since $u^{2\ell}v(u)\neq0$, the multiplicities of $u$ as a root of these polynomials are exactly two and one, respectively.
Lemma~\ref{lem:g4-mult-line} gives $I_P(h_0,T)=2$ and $I_P(a,T)=1$.
By Lemma~\ref{lem:g4-mult-unit}\textup{(1)}, we have $(h_0,b)A=(h_0,T)A$, whence $I_P(h_0,b)=I_P(h_0,T)=2$.

\noindent\textup{(2)} Suppose that $e=2\ell+1$.
In this case~\eqref{eq:g4-zs-restriction} gives
\[
 \begin{aligned}
  h_0(U,1,0)&=-U^{2\ell+2}s_\ell(U,1)^2
              =(U-u)^2\bigl(-U^{2\ell+2}v(U)^2\bigr),\\
  b(U,1,0)&=s_\ell(U,1)=(U-u)v(U).
 \end{aligned}
\]
Again the factors remaining after removing the displayed powers of $U-u$ are nonzero at $U=u$.
Thus Lemma~\ref{lem:g4-mult-line} gives $I_P(h_0,T)=2$ and $I_P(b,T)=1$.
Now $(h_0,a)A=(h_0,T)A$ by Lemma~\ref{lem:g4-mult-unit}\textup{(2)}, so $I_P(h_0,a)=I_P(h_0,T)=2$.
\end{proof}

\subsection{Cancellation of the linear terms and the factor $T^4$}\label{subsec:g4-zs-four}

Lemma~\ref{lem:g4-mult-two} gives one of the two multiplicities on the right of~\eqref{eq:g4-11-product}.
We now compute the other one.

Suppose first that $e=2\ell$ (i.e., $p\equiv1\pmod4$).
Since $I_P(h_0,b)=2$, it remains to compute $I_P(h_0,a)$.
Lemmas~\ref{lem:g4-mult-line} and~\ref{lem:g4-mult-two}\textup{(1)} give
\[
 I_P(a,T^N)=NI_P(a,T)=N
\]
for every positive integer $N$.
Thus if we can write $(h_0,a)A$ in the form $(a,T^N)A$, the exponent $N$ will be the desired intersection multiplicity.

Since $a$ is one of the generators, we can subtract $ad$ from $h_0=ad-bc$ without changing the ideal.
Moreover, $b$ is a unit times $T$ by Lemma~\ref{lem:g4-mult-unit}\textup{(1)}.
It follows that
\begin{equation}\label{eq:g4-10-reduce-a}
 (h_0,a)A=(ad-bc,a)A=(a,bc)A=(a,Tc)A.
\end{equation}
This accounts for one factor of $T$.
To find out how many more factors of $T$ we can obtain from $c$ modulo $a$, we are free to add a multiple of $a$ to $c$.
Indeed, the resulting change in $Tc$ is again a multiple of $a$.
We will use this freedom to cancel the linear term of $c$ in $T$.

Suppose next that $e=2\ell+1$ (i.e., $p\equiv3\pmod4$).
Here it remains to compute $I_P(h_0,b)$.
Reducing $h_0$ modulo $b$ leaves $ad$, and $a$ is a unit times $T$ by Lemma~\ref{lem:g4-mult-unit}\textup{(2)}.
Hence
\begin{equation}\label{eq:g4-10-reduce-b}
 (h_0,b)A=(ad-bc,b)A=(b,ad)A=(b,Td)A.
\end{equation}
Since $I_P(b,T^N)=N$ by Lemmas~\ref{lem:g4-mult-line} and~\ref{lem:g4-mult-two}\textup{(2)}, we now seek to cancel the linear term of $d$ by adding a multiple of $b$.

\begin{lemma}\label{lem:g4-mult-four}
For every $P\in Z_s$, the following assertions hold in $A$.
\begin{enumerate}[label=\textup{(\arabic*)}]
 \item If $e=2\ell$ (i.e., $p\equiv1\pmod4$), then $c+eTa$ is a unit times $T^3$, and
 \[
  (h_0,a)A=(a,T^4)A,\qquad I_P(h_0,a)=4.
 \]
 \item If $e=2\ell+1$ (i.e., $p\equiv3\pmod4$), then $d+eTb$ is a unit times $T^3$, and
 \[
  (h_0,b)A=(b,T^4)A,\qquad I_P(h_0,b)=4.
 \]
\end{enumerate}
\end{lemma}

\begin{proof}
Recall that $s_r$ stands for $s_r(U,1)$.
In~\eqref{eq:g4-zs-gamma}, the exponent $i$ of $T$ satisfies
$i+2r=5e-j$.
For fixed $j$, increasing $i$ by two decreases $r$ by one.
This is how the adjacent coefficients in~\eqref{eq:g4-mult-nonzero} enter the calculation.

\noindent\textup{(1)} Suppose that $e=2\ell$.
By~\eqref{eq:g4-M-def}, we have $a=\gamma_{2e}$ and $c=\gamma_{2e-1}$.
The summation conditions in~\eqref{eq:g4-zs-gamma} are therefore
\[
 \begin{aligned}
  i+2r&=5e-2e=3e=2(2e-\ell) &&\text{for }a,\\
  i+2r&=5e-(2e-1)=3e+1=2(2e-\ell)+1 &&\text{for }c.
 \end{aligned}
\]
Thus $a$ contains only even powers of $T$ and $c$ only odd powers.
Taking $i=0$ for $a$ and $i=1$ for $c$ gives $r=2e-\ell$ in both cases.
It follows that
\[
 a\equiv s_{2e-\ell}\pmod{T^2A},\qquad
 c\equiv-eTs_{2e-\ell}\pmod{T^3A}.
\]
In particular, Lemma~\ref{lem:g4-s-sym} and $P\in Z_s$ give
\[
 \left(\frac cT\right)(P)
 =-e s_{2e-\ell}(u,1)=-e u^{2(e-\ell)}s_\ell(u,1)=0.
\]
Thus $c/T$ is still a nonunit in $A$.

Keeping $U$ as a variable, we see that the linear term of $c$ is $-eT$ times the constant term of $a$.
Adding $eTa$ to $c$ therefore cancels the entire linear term as a polynomial in $U$.
This operation gives
\[
 (a,Tc)A=\bigl(a,T(c+eTa)\bigr)A,
\]
since $T(c+eTa)-Tc=eT^2a$.

The polynomial $c+eTa$ contains only odd powers of $T$, so the next possible term is cubic.
To find its coefficient, we need the quadratic term of $a$ and the cubic term of $c$.
The corresponding indices $i=2$ and $i=3$ both give $r=2e-\ell-1$ in the summation conditions above.
Hence
\[
 \begin{aligned}
  a&\equiv s_{2e-\ell}+\binom e2T^2s_{2e-\ell-1}
     &&\pmod{T^4A},\\
  c&\equiv-eTs_{2e-\ell}-\binom e3T^3s_{2e-\ell-1}
     &&\pmod{T^5A}.
 \end{aligned}
\]
Here we use the convention $\binom ei=0$ for $i>e$ from Section~\ref{subsec:g4-coefficients}.
In particular, when $p=5$ and $e=2$, the cubic term of $c$ is zero.
Multiplying the first congruence by $eT$ and adding the second gives
\[
 c+eTa\equiv
 \left(e\binom e2-\binom e3\right)T^3s_{2e-\ell-1}
 \pmod{T^5A}.
\]

The scalar in parentheses will also occur in part~\textup{(2)} below.
Since $s_{0}=1$ and $P\in Z_s$ imply $\ell \geq 1$ (hence $p\geq5$), we may divide by $2$ and $3$ in $k$.
Using $2e=p-1$, we have $e=-1/2$ in $k$ and obtain
\begin{equation}\label{eq:g4-10-scalar}
 \begin{aligned}
  e\binom e2-\binom e3
  &=\frac{e(e-1)}6\bigl(3e-(e-2)\bigr)
    =\frac{e(e-1)(e+1)}3\\
  &=\frac{(-1/2)(-3/2)(1/2)}3=\frac18.
 \end{aligned}
\end{equation}
We have thus shown that $T^3$ divides $c+eTa$.
After division by $T^3$, the terms in $T^5A$ lie in $T^2A$ and hence vanish at $P$.
Consequently,
\[
 \left(\frac{c+eTa}{T^3}\right)(P)
 =\frac18s_{2e-\ell-1}(u,1)\neq0
\]
by~\eqref{eq:g4-mult-nonzero}.
Thus $c+eTa$ is a unit times $T^3$ in $A$.
Combining this with the factor $T$ in~\eqref{eq:g4-10-reduce-a} gives
\[
 (h_0,a)A=(a,Tc)A=\bigl(a,T(c+eTa)\bigr)A=(a,T^4)A.
\]
By Lemmas~\ref{lem:g4-mult-line} and~\ref{lem:g4-mult-two}\textup{(1)}, we conclude that
\[
 I_P(h_0,a)=I_P(a,T^4)=4I_P(a,T)=4.
\]

\noindent\textup{(2)} Suppose that $e=2\ell+1$.
In this case we have $b=\gamma_{4e+1}$ and $d=\gamma_{4e}$, so the conditions in~\eqref{eq:g4-zs-gamma} become
\[
 \begin{aligned}
  i+2r&=5e-(4e+1)=e-1=2\ell &&\text{for }b,\\
  i+2r&=5e-4e=e=2\ell+1 &&\text{for }d.
 \end{aligned}
\]
For $b$ the choices $i=0,2$ give $r=\ell,\ell-1$, respectively.
For $d$ the choices $i=1,3$ give the same two indices.
Thus
\[
 \begin{aligned}
  b&\equiv s_\ell+\binom e2T^2s_{\ell-1} &&\pmod{T^4A},\\
  d&\equiv-eTs_\ell-\binom e3T^3s_{\ell-1} &&\pmod{T^5A}.
 \end{aligned}
\]
The linear term of $d$ is $-eT$ times the constant term of $b$.
Cancelling it and using~\eqref{eq:g4-10-scalar}, we obtain
\[
 d+eTb\equiv\frac18T^3s_{\ell-1}\pmod{T^5A}.
\]
By~\eqref{eq:g4-mult-nonzero},
\[
 \left(\frac{d+eTb}{T^3}\right)(P)=\frac18s_{\ell-1}(u,1)\neq0.
\]
Hence $d+eTb$ is a unit times $T^3$.
Since $T(d+eTb)-Td=eT^2b$, we deduce from~\eqref{eq:g4-10-reduce-b} that
\[
 (h_0,b)A=(b,Td)A=\bigl(b,T(d+eTb)\bigr)A=(b,T^4)A.
\]
It follows from Lemmas~\ref{lem:g4-mult-line} and~\ref{lem:g4-mult-two}\textup{(2)} that
\[
 I_P(h_0,b)=I_P(b,T^4)=4I_P(b,T)=4.
\]
\end{proof}

\subsection{The effect of $d^p$ on the local ideal}\label{subsec:g4-zs-power}

We continue to work at $P=[u:1:0]\in Z_s$ on the chart $V=1$, with $A=k[U,T]_{(U-u,T)}$.
By Lemmas~\ref{lem:g4-mult-two} and~\ref{lem:g4-mult-four}, both intersection multiplicities on the right of~\eqref{eq:g4-11-product} are finite.
Their values are
\[
 \begin{array}{cc|cc}
  e&p\bmod4&I_P(h_0,a)&I_P(h_0,b)\\ \hline
  2\ell&1&4&2\\
  2\ell+1&3&2&4
 \end{array}
\]
Thus we can compute $I_P(h_0,ab^{p-1})$ by additivity.
It remains to show that adding $d^p$ to $ab^{p-1}$ leaves the ideal $(h_0,ab^{p-1})A$ unchanged.

Since $h_0$ is a generator of both ideals in~\eqref{eq:g4-zs-ideal}, we work in the quotient
\[
 B:=A/(h_0)A.
\]
We use the same letters for the residue classes in $B$.
Since $h_0(P)=0$, evaluation at $P$ is well-defined on $B$.
The ring $B$ is local, and an element of $B$ is a unit if and only if its value at $P$ is nonzero.
The inverse images of $(h_1)B$ and $(ab^{p-1})B$ under the quotient map $A\to B$ are $(h_0,h_1)A$ and $(h_0,ab^{p-1})A$, respectively.
Thus it suffices to show that $(h_1)B=(ab^{p-1})B$.

If we can write $d^p=ab^{p-1}w$ in $B$, then $h_1=ab^{p-1}+d^p=ab^{p-1}(1+w)$.
Divisibility alone leaves open the possibility that $w(P)=-1$, in which case $1+w$ would fail to be a unit.
We will show that we can choose $w$ with $w(P)=0$.
Then $1+w$ is a unit, as required.
This argument avoids division by $a$ or $b$ in $B$.

\medskip
\noindent\textbf{Using the cancellation in Lemma~\ref{lem:g4-mult-four}.}
In $B$ we have $ad=bc$.
Adding $eTab$ to both sides brings the two expressions $c+eTa$ and $d+eTb$ from Lemma~\ref{lem:g4-mult-four} into the same identity, say
\begin{equation}\label{eq:g4-11-row}
 a(d+eTb)=b(c+eTa).
\end{equation}
By Lemmas~\ref{lem:g4-mult-unit} and~\ref{lem:g4-mult-four}, on one side of this identity the two factors are unit multiples of $T$ and $T^3$, respectively.
Thus the product on either side generates $(T^4)B$.
We will use this relation to extract the required factors of $a$ and $b$ from $d^p$.

\begin{lemma}\label{lem:g4-zs-power}
There exists an element $w\in B$ such that $d^p=ab^{p-1}w$ and $w(P)=0$.
\end{lemma}

\begin{proof}
\noindent\textup{(1)} Suppose that $e=2\ell$.
By Lemmas~\ref{lem:g4-mult-unit}\textup{(1)} and~\ref{lem:g4-mult-four}\textup{(1)}, $b$ is a unit times $T$ and $c+eTa$ is a unit times $T^3$.
The images of these units remain units in $B$.
The right-hand side of~\eqref{eq:g4-11-row} is therefore a unit times $T^4$, so
\begin{equation}\label{eq:g4-11-even-four}
 \bigl(a(d+eTb)\bigr)B=(T^4)B.
\end{equation}

Our aim is to extract one factor of $a$ and $p-1$ factors of $b$ from $d^p$.
Since $b$ is a unit times $T$, it suffices to extract one factor of $a$ and $p-1$ factors of $T$.

We first consider how to extract a factor of $a$.
By~\eqref{eq:g4-11-even-four}, we know that $T^4$ is a multiple of $a$ in $B$.
This suggests considering the ideal $J:=(a,T^2)B$.
Indeed, its square is given by $J^2=(a^2,aT^2,T^4)B$, so every generator of $J^2$ is a multiple of $a$.

To make use of this observation, we first show that $d\in J$.
We also compare $a$ with $d+eTb$, since the latter appears in~\eqref{eq:g4-11-even-four}.

For $a=\gamma_{2e}$ and $d=\gamma_{4e}$, the values of $5e-j$ in~\eqref{eq:g4-zs-gamma} are $3e$ and $e$, respectively.
Both are even, so only even powers of $T$ occur in $a$ and $d$.
In particular, their constant terms determine them modulo $T^2B$.
Also, $eTb$ is a multiple of $T^2$ since $b\in TB$.
Using Lemma~\ref{lem:HW_infinity} for the constant terms gives
\[
 a\equiv U^{2\ell}s_\ell,\qquad
 d+eTb\equiv d\equiv s_\ell\pmod{T^2B}.
\]
Consequently,
\[
 a\equiv U^{2\ell}d
 \equiv U^{2\ell}(d+eTb)\pmod{T^2B}.
\]
Since $u\neq0$, the element $U^{2\ell}$ is a unit in $B$.
Subtracting a multiple of $T^2$ from a generator and multiplying it by a unit do not change the ideal generated together with $T^2$.
Hence
\[
 J=(a,T^2)B=(d,T^2)B=(d+eTb,T^2)B.
\]
In particular, $d\in J$, and hence $d^p\in J^p$.

We now examine how to extract factors of both $a$ and $T$ from powers of $J$.
For this purpose, we compute $J^2$ using two different generating sets for $J$ so that $a(d+eTb)$ appears among the generators of $J^2$.
Using~\eqref{eq:g4-11-even-four}, we obtain
\[
 \begin{aligned}
  J^2
  &=(a,T^2)(d+eTb,T^2)B=\bigl(a(d+eTb),\,aT^2,\,(d+eTb)T^2,\,T^4\bigr)B\\
  &=\bigl(aT^2,\,(d+eTb)T^2,\,T^4\bigr)B=T^2(a,d+eTb,T^2)B=T^2J.
 \end{aligned}
\]
In the third equality we omitted $a(d+eTb)$ because it is a multiple of $T^4$, which is already among the generators.

Furthermore, using~\eqref{eq:g4-11-even-four} again, we can replace the generator $T^4$ of $(aT^2,T^4)B$ by $a(d+eTb)$.
Thus
\[
 \begin{aligned}
  T^2J=(aT^2,T^4)B=\bigl(aT^2,a(d+eTb)\bigr)B=a(T^2,d+eTb)B=aJ.
 \end{aligned}
\]
We have therefore shown that
\begin{equation}\label{eq:g4-11-even-J}
 J^2=T^2J=aJ.
\end{equation}

Recall that we want to extract one factor of $a$ and at least $p-1$ factors of $T$ from $d^p$.
We will do so while retaining a factor of $J$, since every element of $J$ vanishes at $P$.

By~\eqref{eq:g4-11-even-J}, each application of $J^2=T^2J$ allows us to extract two factors of $T$ while reducing the exponent of $J$ by one.
We therefore apply this equality repeatedly until only $J^2$ remains, and then use $J^2=aJ$ once to extract a factor of $a$.
More explicitly, for $N\geq3$ we have $J^N=J^{N-2}J^2=T^2J^{N-1}$, so
\[
 \begin{aligned}
  d^p\in J^p
  &=T^2J^{p-1}=\cdots=T^{2(p-2)}J^2=aT^{2p-4}J\subseteq aT^{p-1}J=ab^{p-1}J.
 \end{aligned}
\]
Here the inclusion follows from $2p-4\geq p-1$, and the last equality follows from the fact that $b$ is a unit times $T$.

\medskip
\noindent\textup{(2)} Suppose that $e=2\ell+1$.
By Lemmas~\ref{lem:g4-mult-unit}\textup{(2)} and~\ref{lem:g4-mult-four}\textup{(2)}, $a$ is a unit times $T$ and $d+eTb$ is a unit times $T^3$.
Now the left-hand side of~\eqref{eq:g4-11-row} is a unit times $T^4$, so
\begin{equation}\label{eq:g4-11-odd-four}
 \bigl(b(c+eTa)\bigr)B=(T^4)B.
\end{equation}

In this case, we need to extract $p-1$ factors of $b$ from $d^p$.
Recall that $d+eTb$ is a unit times $T^3$.
Writing $d=(d+eTb)-eTb$, we obtain $d\in(T^3,Tb)B=T(b,T^2)B$.
This suggests putting $J:=(b,T^2)B$.
Then $d\in TJ$, and hence $d^p\in T^pJ^p$.
Since $a$ is a unit times $T$, the factor $T^p$ already provides the required factor of $a$.
It remains to extract $p-1$ factors of $b$ from $J^p$ while retaining a factor of $J$.

To extract one factor of $b$ at each step, we show that $J^2=bJ$.
Since $J^2=(b^2,bT^2,T^4)B$ and $T^4$ is a unit times $b(c+eTa)$ by~\eqref{eq:g4-11-odd-four}, it suffices to verify that $c+eTa\in J$.

For $b=\gamma_{4e+1}$ and $c=\gamma_{2e-1}$, the values of $5e-j$ in~\eqref{eq:g4-zs-gamma} are $e-1$ and $3e+1$, respectively.
Both are even, so only even powers of $T$ occur in $b$ and $c$.
Also, $eTa$ is a multiple of $T^2$ since $a\in TB$.
Hence Lemma~\ref{lem:HW_infinity} gives
\[
 b\equiv s_\ell,\qquad
 c+eTa\equiv c\equiv U^{2\ell+2}s_\ell\pmod{T^2B}.
\]
Consequently,
\[
 c+eTa\equiv U^{2\ell+2}b\pmod{T^2B},
\]
which shows that $c+eTa\in(b,T^2)B=J$.

We can therefore replace the generator $T^4$ by $b(c+eTa)$ using~\eqref{eq:g4-11-odd-four} to obtain
\[
 \begin{aligned}
  J^2
  =(b^2,bT^2,T^4)B=\bigl(b^2,bT^2,b(c+eTa)\bigr)B=b(b,T^2,c+eTa)B=bJ.
 \end{aligned}
\]
It follows that for $N\geq2$ we have $J^N=J^{N-2}J^2=bJ^{N-1}$.
Applying this equality $p-1$ times gives $J^p=bJ^{p-1}=b^2J^{p-2}=\cdots=b^{p-1}J$.
Consequently,
\[
 d^p\in T^pJ^p=T^pb^{p-1}J
 \subseteq Tb^{p-1}J=ab^{p-1}J,
\]
where the last equality holds because $a$ is a unit times $T$.

\medskip
In either case, we have shown that $d^p\in ab^{p-1}J$, where $J$ is the ideal defined in the corresponding case.
Since $P\in Z_s$, we have $a(P)=b(P)=T(P)=0$ by Lemma~\ref{lem:HW_infinity}.
Thus every element of $J$ vanishes at $P$.
It follows that there exists an element $w\in J$ such that $d^p=ab^{p-1}w$ and $w(P)=0$.
This completes the proof.
\end{proof}

\begin{proof}[Proof of Proposition~\ref{prop:g4-mult-h1}]
By Lemma~\ref{lem:g4-zs-power}, there exists an element $w\in B$ such that $d^p=ab^{p-1}w$ and $ w(P)=0$.
Hence $h_1=ab^{p-1}+d^p=ab^{p-1}(1+w)$.
Since $(1+w)(P)=1$, the element $1+w$ is a unit in $B$.
Consequently, $(h_1)B=(ab^{p-1})B$.
Taking inverse images under $A\to B$ yields $(h_0,h_1)A=(h_0,ab^{p-1})A$, proving~\eqref{eq:g4-zs-ideal}.

Finally, by~\eqref{eq:g4-11-product} and
Lemmas~\ref{lem:g4-mult-two} and~\ref{lem:g4-mult-four}, we obtain
\[
 \begin{aligned}
  I_P(h_0,h_1)
  &=I_P(h_0,ab^{p-1})=I_P(h_0,a)+(p-1)I_P(h_0,b)\\
  &=\begin{cases}
   4+2(p-1)=2(p+1)&\text{if }e=2\ell\ \bigl(i.e.,\ p\equiv1\pmod4\bigr),\\
   2+4(p-1)=2(2p-1)&\text{if }e=2\ell+1\ \bigl(i.e.,\ p\equiv3\pmod4\bigr),
  \end{cases}
 \end{aligned}
\]
as desired.
\end{proof}

By Proposition~\ref{prop:common-zeros-infinity}, this accounts for all points of $Z_\infty$ when $e=2\ell$ (i.e., $p\equiv1\pmod4$).
When $e=2\ell+1$ (i.e., $p\equiv3\pmod4$), the two points $[0:1:0]$ and $[1:0:0]$ remain.
At each of them $b$ is a unit, since $b|_{T=0}=s_\ell$ by
Lemma~\ref{lem:HW_infinity} and neither point belongs to $Z_s$.
We use this fact in Section~\laterref{sec:axes}{6} to compute the two remaining intersection multiplicities.

\section{The two remaining points at infinity}\label{sec:axes}

We retain the notation of Sections~\ref{sec:coeff}--\ref{sec:zs}.
By Proposition~\ref{prop:common-zeros-infinity}, if $e=2\ell$
(i.e., $p\equiv1\pmod4$), then $Z_\infty=Z_s$.
In this case Proposition~\ref{prop:g4-mult-h1} gives the intersection
multiplicity at every point at infinity.
If $e=2\ell+1$ (i.e., $p\equiv3\pmod4$), then
\[
 Z_\infty\smallsetminus Z_s=\{[0:1:0],[1:0:0]\}.
\]
We compute the intersection multiplicities at these two points.

\subsection{A choice of local generators}\label{subsec:g4-axes-generators}

\begin{proposition}\label{prop:g4-mult-axes}
Suppose that $e=2\ell+1$ (i.e., $p\equiv3\pmod4$).
At each of the points $P=[0:1:0]$ and $P=[1:0:0]$, we have
\[
 I_P(h_0,h_1)=e(e+1).
\]
\end{proposition}

Throughout this section we assume that $e=2\ell+1$
(i.e., $p\equiv3\pmod4$).
Interchanging $U$ and $V$ leaves $F(X)$ and hence $h_0,h_1$
unchanged, so it suffices to treat $P=[0:1:0]$.
On the chart $V=1$, the point $P$ is the origin in the $(U,T)$-plane.
As in Section~\ref{sec:zs}, we use the same letters for the
dehomogenized polynomials and put
\[
 A=\mathcal O_{\mathbb P^2,P}=k[U,T]_{(U,T)}.
\]
Unless otherwise specified, degree in this section means total
degree in $U,T$.

At the points of $Z_s$, all four entries of $M$ vanish.
Here Lemma~\ref{lem:HW_infinity} gives $d(P)=0$ and
\[
 b(P)=s_\ell(0,1)=(-1)^\ell\binom e\ell\neq0.
\]
Indeed, setting $U=0$ and $V=1$ in~\eqref{eq:Gm} gives
$G(z)^e=z^e(z-1)^e$, and we take the coefficient of $z^{2e-\ell}$.
The last inequality follows from $0\leq\ell\leq e<p$.
In particular, $b$ is a unit in $A$, including when $p=3$ and $\ell=0$.

Our aim is to apply Lemma~\ref{lem:intersection-facts}\textup{(2)}.
For this purpose it suffices to find two generators of $(h_0,h_1)A$
whose lowest-degree homogeneous parts have degrees $e$ and $e+1$
and have no common linear factor.
In $h_0=ad-bc$, the terms $ad$ and $bc$ could contribute to the
same homogeneous part, so we would have to check for cancellation.
In $h_1=ab^{p-1}+d^p$, the coefficient of $a$ is already a unit.
We therefore keep $h_1$ and eliminate $a$ from $h_0=ad-bc$ to obtain
a second generator in which the coefficient of $c$ is a unit.
This will reduce the calculation to the lowest-degree homogeneous
parts of the two entries $a,c$ in the first column of $M$.

\begin{lemma}\label{lem:g4-axes-reduce}
At $P=[0:1:0]$, we have
\begin{equation}\label{eq:g4-12-generators}
 (h_0,h_1)A=(ab^{p-1}+d^p,\,cb^p+d^{p+1})A.
\end{equation}
Suppose that the lowest-degree homogeneous parts of $a$ and $c$
have degrees $e$ and $e+1$, respectively.
Then the lowest-degree homogeneous parts of the two generators
on the right are obtained by multiplying those of $a$ and $c$
by $b(P)^{p-1}$ and $b(P)^p$, respectively.
\end{lemma}

\begin{proof}
The term $adb^{p-1}$ occurs in both $dh_1$ and $b^{p-1}h_0$.
Taking their difference gives
\[
 \begin{aligned}
  dh_1-b^{p-1}h_0
  &=d(ab^{p-1}+d^p)-b^{p-1}(ad-bc)=cb^p+d^{p+1}.
 \end{aligned}
\]
Conversely, since $b$ is a unit in $A$, we can recover $h_0$ as
\[
 h_0=b^{-(p-1)}\bigl(dh_1-(cb^p+d^{p+1})\bigr).
\]
This proves~\eqref{eq:g4-12-generators}.

We now compare the degrees of the terms in these two generators.
Since $P$ is the origin and $d(P)=0$, the polynomial $d(U,1,T)$
has zero constant term.
Thus every monomial of $d$ has degree at least one.
A product of $p$ such monomials has degree at least $p$, and the
same argument applies to a product of $p+1$ monomials.
Equivalently, in $k[U,T]$ we have
\[
 d\in(U,T),\qquad d^p\in(U,T)^p,\qquad d^{p+1}\in(U,T)^{p+1}.
\]
Since $p=2e+1$, we have $p>e$ and $p+1>e+1$.
Consequently, $d^p$ contributes no terms of degree at most $e$
to the first generator, and $d^{p+1}$ contributes no terms of
degree at most $e+1$ to the second.

For the products, recall that if $f_r$ is the lowest-degree
homogeneous part of a polynomial $f$, of degree $r$, then for
any polynomial $g$ we have
\[
 fg-g(0,0)f_r=(f-f_r)g+f_r\bigl(g-g(0,0)\bigr)\in(U,T)^{r+1}.
\]
Indeed, $f-f_r\in(U,T)^{r+1}$ and $g-g(0,0)\in(U,T)$.
Thus if $g(0,0)\neq0$, the lowest-degree homogeneous part of $fg$
is $g(0,0)f_r$.
Applying this first to $ab^{p-1}$ and then to $cb^p$ gives the
two nonzero factors $b(P)^{p-1}$ and $b(P)^p$, as claimed.
\end{proof}

\subsection{The lowest-degree homogeneous parts of $a$ and $c$}\label{subsec:g4-axes-lowest}

By~\eqref{eq:g4-M-def}, we have $a=\gamma_{2e}$ and $c=\gamma_{2e-1}$.
For each of these two indices $j$, we need the terms of lowest
degree in $U,T$ in the coefficient of $X^j$ in $F(X)^e$.
On the chart $V=1$ we have
\[
 F(X)=(X-T)(X^2-U^2)(X^2-1).
\]
The product of the first two factors is homogeneous in $X,U,T$.
In its $e$-th power, fixing the exponent of $X$ therefore determines
the total degree in $U,T$ of the corresponding coefficient, provided
that the coefficient is nonzero.
This is why we separate the last factor and put
\begin{equation}\label{eq:g4-axes-cubic}
 D(X):=(X-T)(X^2-U^2),\qquad
 D(X)^e=\sum_{j=0}^{3e}\delta_j X^j.
\end{equation}
We set $\delta_j=0$ for $j<0$ or $j>3e$.

\begin{lemma}\label{lem:g4-axes-lowest}
The lowest-degree homogeneous parts of $a$ and $c$ and their
degrees in $U,T$ are as follows.
\[
 \begin{array}{c|cc}
  \text{Entry}&\text{Lowest-degree homogeneous part}&\text{Degree}\\ \hline
  a=\gamma_{2e}&(-1)^e\delta_{2e}&e\\
  c=\gamma_{2e-1}&(-1)^e\delta_{2e-1}&e+1
 \end{array}
\]
\end{lemma}

\begin{proof}
\noindent\textbf{The terms contributing to the coefficient of $X^j$.}
Fix $0\leq j\leq3e$.
To recover $\gamma_j$ from~\eqref{eq:g4-axes-cubic}, we first
expand the remaining factor by the binomial theorem,
\[
 (X^2-1)^e=\sum_{i=0}^e\binom ei(X^2)^i(-1)^{e-i}
           =\sum_{i=0}^e(-1)^{e-i}\binom ei X^{2i}.
\]
Multiplying the two expansions, we obtain
\[
 \begin{aligned}
  F(X)^e
  &=D(X)^e(X^2-1)^e=\left(\sum_{r=0}^{3e}\delta_r X^r\right)
    \left(\sum_{i=0}^e(-1)^{e-i}\binom ei X^{2i}\right)\\
  &=\sum_{i=0}^e\sum_{r=0}^{3e}
    (-1)^{e-i}\binom ei\delta_r X^{r+2i}.
 \end{aligned}
\]
Fix $i$ and choose the term in $X^{2i}$ from the second factor.
For the product to contribute to the coefficient of $X^j$,
the exponent $r$ chosen from the first factor must satisfy
$r+2i=j$.
If $j-2i\geq0$, we therefore take $\delta_{j-2i}X^{j-2i}$ from
the first factor.
If $j-2i<0$, there is no such term and the contribution is zero.
Summing over $i$ and separating the term for $i=0$, we obtain
\begin{equation}\label{eq:g4-axes-convolution}
 \begin{aligned}
  \gamma_j
  &=\sum_{i=0}^e(-1)^{e-i}\binom ei\delta_{j-2i}=(-1)^e\delta_j+
    \sum_{i=1}^e(-1)^{e-i}\binom ei\delta_{j-2i}.
 \end{aligned}
\end{equation}

\medskip
\noindent\textbf{Why the constant term of $(X^2-1)^e$ gives the lowest possible degree.}
The polynomial $D(X)^e$ is homogeneous of degree $3e$ in $X,U,T$.
Every monomial $U^vT^wX^r$ occurring in $\delta_r X^r$ therefore
satisfies $v+w+r=3e$.
In particular, every monomial of $\delta_r$ has degree $3e-r$ in $U,T$.

For $i=0$ in~\eqref{eq:g4-axes-convolution}, we take the constant
term $(-1)^e$ of $(X^2-1)^e$, and the resulting term
$(-1)^e\delta_j$ is homogeneous of degree $3e-j$ if it is nonzero.
For $i\geq1$, the exponent of $X$ contributed by $D(X)^e$ is
smaller by $2i$.
The degree in $U,T$ of each monomial of $\delta_{j-2i}$ is
therefore larger by $2i$, since
\[
 3e-(j-2i)=(3e-j)+2i\geq(3e-j)+2.
\]
It follows that there are no terms of degree less than $3e-j$
in $\gamma_j$, and only the term with $i=0$ can contribute to
the homogeneous part of degree $3e-j$.
For the two indices of interest, the comparison is
\[
 \begin{array}{c|c|c|c}
  \text{Entry}&3e-j&\text{Term for }i=0&\text{Degrees for }i\geq1\\ \hline
  a=\gamma_{2e}&e&(-1)^e\delta_{2e}&\geq e+2\\
  c=\gamma_{2e-1}&e+1&(-1)^e\delta_{2e-1}&\geq e+3
 \end{array}
\]

\medskip
\noindent\textbf{Nonvanishing of the two coefficients.}
To show that the terms in the third column give the actual
lowest-degree homogeneous parts, it remains to check that
$\delta_{2e}$ and $\delta_{2e-1}$ are nonzero polynomials.
For each coefficient it suffices to find one specialization at
which it remains nonzero.

Setting $U=0$ gives $D(X)^e=X^{2e}(X-T)^e$.
The coefficient of $X^{2e}$ is the constant term of $(X-T)^e$,
so
\[
 \delta_{2e}(0,T)=(-T)^e\neq0.
\]
Setting $T=0$ gives $D(X)^e=X^e(X^2-U^2)^e$.
To obtain $X^{2e-1}$ we now need $X^{e-1}$ from $(X^2-U^2)^e$.
Since $e=2\ell+1$, we have $e-1=2\ell$.
Choosing $X^2$ from $\ell$ of the $e$ factors gives
\[
 \delta_{2e-1}(U,0)=\binom e\ell(-U^2)^{e-\ell}\neq0,
\]
where we used $0\leq\ell\leq e<p$.
Thus both terms in the third column are nonzero, as required.
\end{proof}

\subsection{The absence of a common linear factor}\label{subsec:g4-axes-disjoint}

By Lemmas~\ref{lem:g4-axes-reduce} and~\ref{lem:g4-axes-lowest}, it remains to show that $\delta_{2e}$ and $\delta_{2e-1}$ have no common linear factor.
Both are homogeneous polynomials in $U,T$ of positive degree.
By Lemma~\ref{lem:binary-form}, such a polynomial vanishes at $[U_0:T_0]\in\mathbb P^1(k)$ if and only if it is divisible by $T_0U-U_0T$.
Thus we need to rule out a common zero on $\mathbb P^1(k)$.

\begin{lemma}\label{lem:g4-axes-disjoint}
For every $[U:T]\in\mathbb P^1(k)$, the coefficients $\delta_{2e}(U,T)$ and $\delta_{2e-1}(U,T)$ do not vanish simultaneously.
\end{lemma}

\begin{proof}
Fix $[U:T]\in\mathbb P^1(k)$ and suppose that both coefficients vanish there.
We evaluate $D(X)$ and all the $\delta_j$ at a representative $(U,T)$ of this point.

\medskip
\noindent\textbf{Moving a simple root to the origin.}
Lemma~\ref{lem:g4-adjacent} rules out the simultaneous vanishing of two consecutive coefficients of the $e$-th power of a monic quadratic with nonzero constant term.
To apply it to the cubic $D(X)$, we would like to factor out $X$ and obtain such a quadratic.
We can do this after moving a simple root of $D(X)$ to the origin.

The three roots $U,-U,T$ of $D(X)$ cannot all coincide.
Indeed, $U=-U=T$ would imply $U=T=0$ since $p$ is odd.
Thus at least one of these three roots is simple.
Choose such a root $\rho$ and write
\[
 D(X+\rho)=X(X-\alpha)(X-\beta).
\]
Since $0$ is a simple root of $D(X+\rho)$, we have $\alpha\beta\neq0$.
The other two roots may coincide.

\medskip
\noindent\textbf{The two coefficients after translation.}
We must verify that the translation does not introduce terms of degrees $2e-1$ and $2e$ in $X$.
By our assumption, $\delta_{2e-1}=\delta_{2e}=0$.
Since $2e+1=p$, we can therefore split the expansion as
\[
 D(X+\rho)^e
 =\sum_{j=0}^{2e-2}\delta_j(X+\rho)^j
  +\sum_{j=p}^{3e}\delta_j(X+\rho)^j.
\]
The first sum has degree at most $2e-2$ in $X$.
For each $j$ in the second sum, characteristic $p$ gives
\[
 \begin{aligned}
  (X+\rho)^j
  &=(X+\rho)^p(X+\rho)^{j-p}=X^p(X+\rho)^{j-p}+\rho^p(X+\rho)^{j-p}.
 \end{aligned}
\]
Every power of $X$ in the first term on the right has exponent at least $p=2e+1$.
The second term has degree at most $j-p\leq3e-p=e-1<2e-1$.
Thus neither sum contributes a term of degree $2e-1$ or $2e$.
This argument also applies when $p=3$ and $e=1$.

\medskip
\noindent\textbf{Applying the recurrence for consecutive coefficients.}
By our choice of $\rho$, we have
\[
 D(X+\rho)^e=X^e\bigl((X-\alpha)(X-\beta)\bigr)^e.
\]
The vanishing of the coefficients of $X^{2e}$ and $X^{2e-1}$ on the left says that the coefficients of $X^e$ and $X^{e-1}$ in the $e$-th power of the quadratic on the right both vanish.
Choose square roots of $\alpha,\beta$ in $k$.
By~\eqref{eq:Gm},
\[
 \bigl((X-\alpha)(X-\beta)\bigr)^e
 =\sum_{r=0}^{2e}s_r(\sqrt{\alpha},\sqrt{\beta})X^{2e-r}.
\]
The exponents $e$ and $e-1$ correspond to $r=e$ and $r=e+1$, respectively, so
\[
 s_e(\sqrt{\alpha},\sqrt{\beta})
 =s_{e+1}(\sqrt{\alpha},\sqrt{\beta})=0.
\]
Since $Q(\sqrt{\alpha},\sqrt{\beta})=\alpha\beta\neq0$, this contradicts Lemma~\ref{lem:g4-adjacent}.
\end{proof}

\begin{proof}[Proof of Proposition~\ref{prop:g4-mult-axes}]
Let $P=[0:1:0]$.
By~\eqref{eq:g4-12-generators}, we may compute $I_P(h_0,h_1)$ using the two generators $ab^{p-1}+d^p$ and $cb^p+d^{p+1}$.
Lemmas~\ref{lem:g4-axes-reduce} and~\ref{lem:g4-axes-lowest} show that their lowest-degree homogeneous parts are
\begin{equation}\label{eq:g4-12-initial}
 (-1)^e b(P)^{p-1}\delta_{2e},\qquad
 (-1)^e b(P)^p\delta_{2e-1},
\end{equation}
of degrees $e$ and $e+1$, respectively.
Since $b(P)\neq0$, Lemma~\ref{lem:g4-axes-disjoint} shows that the two forms in~\eqref{eq:g4-12-initial} have no common projective zero and hence no common linear factor.
Lemma~\ref{lem:intersection-facts}\textup{(2)} now gives
\[
 I_P(h_0,h_1)=e(e+1).
\]
By symmetry in $U,V$, the same equality holds at $[1:0:0]$.
\end{proof}

\section{Extraneous solutions and the proof of the main theorem}\label{sec:affine}

We return to an arbitrary odd prime $p$ and to homogeneous coordinates $[U:V:T]$ on $\mathbb P^2$.
We retain the notation of Sections~\ref{sec:coeff} and~\ref{sec:plane}.
In particular, $k=\overline{\mathbb F}_p$, $e=(p-1)/2$ and $\ell=\lfloor e/2\rfloor$.
Recall from~\eqref{eq:g4-affine-set}, \eqref{eq:g4-three-sets}, and~\eqref{eq:disjoint-intersection-points} that
\[
 Z=V(h_0,h_1)=Z_\infty\sqcup E\sqcup\mathcal S,
 \qquad \mathcal S=V(h_0,h_1,h_2)\smallsetminus V(T).
\]
By Proposition~\ref{prop:g4-affine-reduction}, it suffices to show that $\mathcal S$ is nonempty.

By the contribution of a subset of $Z$ we mean the sum of $I_P(h_0,h_1)$ over its points.
We first use Sections~\ref{sec:zs} and~\ref{sec:axes} to compute the contributions of $Z$ and $Z_\infty$.
To show that a positive contribution remains for $\mathcal S$, an upper bound for the contribution of $E$ will suffice.
We obtain such a bound by comparing $I_P(h_0,h_1)$ with $I_P(b,d)$ at each point of $E$ and then applying B\'ezout's theorem to $b=0$ and $d=0$.

\subsection{B\'ezout's theorem and the contribution at infinity}\label{subsec:g4-bezout-infty}

\begin{lemma}\label{lem:g4-bezout-infty}
The curves $h_0=0$ and $h_1=0$ have no common component, so $Z$ is finite.
Their total intersection multiplicity and the contribution at infinity are given by
\begin{align}
 \sum_{P\in Z}I_P(h_0,h_1)&=4pe^2,\label{eq:g4-bezout-total}\\
 \sum_{P\in Z_\infty}I_P(h_0,h_1)
 &=\begin{cases}
   4e(e+1)&\text{if }e=2\ell\ \bigl(i.e.,\ p\equiv1\pmod4\bigr),\\
   10e^2-4e-2&\text{if }e=2\ell+1\ \bigl(i.e.,\ p\equiv3\pmod4\bigr).
  \end{cases}\label{eq:g4-bezout-infty}
\end{align}
\end{lemma}

\begin{proof}
Proposition~\ref{prop:common-zeros-infinity} lists all the points of $Z_\infty$.
By Propositions~\ref{prop:g4-mult-h1} and~\ref{prop:g4-mult-axes}, the intersection multiplicity $I_P(h_0,h_1)$ is finite at every one of these points.
This verifies the hypothesis of Proposition~\ref{prop:finite-test}.
Thus $h_0$ and $h_1$ have no common component, $Z$ is finite, and~\eqref{eq:affine-intersection-balance} holds.
Since $\deg h_0=4e$ and $\deg h_1=pe$ by Proposition~\ref{prop:degrees},
B\'ezout's theorem gives the total $(4e)(pe)=4pe^2$ in~\eqref{eq:g4-bezout-total}.

We now sum the local contributions at infinity.
If $e=2\ell$, then $Z_\infty=Z_s$ consists of $e$ points by Proposition~\ref{prop:common-zeros-infinity}.
Each contributes $2(p+1)$ by Proposition~\ref{prop:g4-mult-h1}.
Since $p=2e+1$, the sum is $e\cdot2(p+1)=2e(2e+2)=4e(e+1)$.
If $e=2\ell+1$, then exactly $e-1$ of the $e+1$ points of $Z_\infty$ belong to $Z_s$.
The remaining two points are $[0:1:0]$ and $[1:0:0]$.
The $e-1$ points of $Z_s$ each contribute $2(2p-1)$ by Proposition~\ref{prop:g4-mult-h1}, and each of the two remaining points contributes $e(e+1)$ by Proposition~\ref{prop:g4-mult-axes}.
Thus the sum is
\[
 \begin{aligned}
  (e-1)\cdot2(2p-1)+2\cdot e(e+1)
  &=(e-1)(8e+2)+2e(e+1)=10e^2-4e-2.
 \end{aligned}
\]
This proves~\eqref{eq:g4-bezout-infty}.
In particular, for $p=3$ we have $e=1$ and $Z_s=\emptyset$.
The two remaining points each contribute $2$, giving a total of $4$ at infinity.
\end{proof}

\subsection{An upper bound for the contribution of $E$}\label{subsec:g4-extra-bound}



By Lemma~\ref{lem:extra-points}, we have $E=V(b,d)\smallsetminus V(a)$.
For $e>1$, the low degrees of $b$ and $d$ suggest applying B\'ezout's theorem to these two forms.
We first relate $I_P(h_0,h_1)$ to $I_P(b,d)$ at each $P\in E$.

\begin{lemma}\label{lem:g4-extra-local}
For every $P\in E$, we have
\[
 I_P(h_0,h_1)=(p-1)I_P(b,d).
\]
\end{lemma}

\begin{proof}
By Proposition~\ref{prop:common-zeros-infinity}, no point of $E$ lies at infinity.
Write $P=[u:v:1]$ and put
\[
 A=\mathcal O_{\mathbb P^2,P}=k[U,V]_{(U-u,V-v)}.
\]
In this proof we set $T=1$ and use the same letters for the dehomogenized polynomials.

\medskip
\noindent\textbf{Replacing $h_1$ by a power of $b$.}
By the definition of $E$ in~\eqref{eq:g4-three-sets}, we have $h_2(P)\neq0$.
Also, $a(P)\neq0$ by~\eqref{eq:extra-points}.
Thus $h_2$ and $a$ are both units in $A$.

The first identity in~\eqref{eq:khs-infinity-relations} relates $h_1$ to $b^{p-1}$.
For the local calculation it is important that this identity holds in the quotient by $(h_0)$, as observed in the proof of Lemma~\ref{lem:extra-points}.
Indeed, the difference $a^{p-1}h_1-b^{p-1}h_2$ is a polynomial multiple of $h_0$.
Setting $T=1$ and passing to the local ring therefore gives
\begin{equation}\label{eq:g4-extra-congruence}
 a^{p-1}h_1\equiv b^{p-1}h_2\pmod{h_0A}.
\end{equation}
Since $a$ and $h_2$ are units in $A$, this congruence gives
\begin{equation}\label{eq:g4-extra-power}
 \begin{aligned}
  (h_0,h_1)A
  &=(h_0,a^{p-1}h_1)A=(h_0,b^{p-1}h_2)A=(h_0,b^{p-1})A.
 \end{aligned}
\end{equation}
The first and last equalities use the fact that multiplying a generator by a unit leaves the ideal unchanged.
For the middle equality, the two second generators differ by a multiple of the first generator $h_0$ by~\eqref{eq:g4-extra-congruence}.

\medskip
\noindent\textbf{The contribution of a single factor of $b$.}
To apply additivity to the product of $p-1$ copies of $b$, we first compute $I_P(h_0,b)$.
Since $b$ is already a generator of $(h_0,b)A$, we can add $bc$ to $h_0=ad-bc$ and then remove the unit $a$.
This gives
\[
 (h_0,b)A=(ad-bc,b)A=(ad,b)A=(d,b)A.
\]
To verify finiteness, observe that~\eqref{eq:g4-extra-power} gives
\[
 (h_0,h_1)A=(h_0,b^{p-1})A\subseteq(h_0,b)A.
\]
By~\eqref{eq:g4-bezout-total} of Lemma~\ref{lem:g4-bezout-infty}, the intersection multiplicity $I_P(h_0,h_1)$ is finite at every point of $Z$.
In particular, since $E\subseteq Z$ by~\eqref{eq:g4-three-sets}, we have $\dim_k\bigl(A/(h_0,h_1)A\bigr)=I_P(h_0,h_1)<\infty$ at the point $P\in E$ under consideration.
The inclusion above shows that $A/(h_0,b)A$ is a quotient of this finite-dimensional $k$-vector space.
Hence $I_P(h_0,b)$ is finite, and we may apply Lemma~\ref{lem:intersection-facts}\textup{(1)} repeatedly to obtain
\[
 \begin{aligned}
  I_P(h_0,h_1)&=I_P(h_0,b^{p-1})=(p-1)I_P(h_0,b)=(p-1)I_P(b,d),
 \end{aligned}
\]
as desired.
\end{proof}

The preceding lemma expresses the contribution of $E$ as
$(p-1)\sum_{P\in E}I_P(b,d)$.
To compute this sum exactly from the sum over $V(b,d)$, we would have to subtract the contributions of the points where $a$ vanishes.
For an upper bound we can retain these terms, since all the intersection multiplicities are nonnegative.

\begin{proposition}\label{prop:g4-extra-bound}
For every odd prime $p$, the contribution of the extraneous solutions satisfies
\[
 \sum_{P\in E}I_P(h_0,h_1)\leq(p-1)e(e-1).
\]
\end{proposition}

\begin{proof}
If $p=3$, then $e=1$ and $b=\gamma_5=1$ because $F(X)$ is monic of degree $5$.
Thus $V(b,d)=\emptyset$ and $E=\emptyset$, so both sides are zero.

Suppose now that $e\geq2$.
It follows from Lemma~\ref{lem:g4-entry-degrees} that $b$ and $d$ are nonzero homogeneous polynomials of positive degrees $e-1$ and $e$.
By~\eqref{eq:g4-h-def}, we have $V(b,d)\subseteq V(h_0,h_1)=Z$.
Since $Z$ is finite by Lemma~\ref{lem:g4-bezout-infty}, so is $V(b,d)$.
Thus the curves $b=0$ and $d=0$ have no common component.
B\'ezout's theorem~\cite[Section~5.3]{Fulton} therefore gives
\begin{equation}\label{eq:g4-bd-total}
 \sum_{P\in V(b,d)}I_P(b,d)=\deg b\cdot\deg d=e(e-1).
\end{equation}

We first apply Lemma~\ref{lem:g4-extra-local} at the points of $E$ and then extend the sum to $V(b,d)$.
Using~\eqref{eq:g4-bd-total}, we obtain
\begin{equation}\label{eq:g4-extra-sum}
 \begin{aligned}
  \sum_{P\in E}I_P(h_0,h_1)
  &=(p-1)\sum_{P\in E}I_P(b,d)\\
  &\leq(p-1)\sum_{P\in V(b,d)}I_P(b,d)=(p-1)e(e-1).
 \end{aligned}
\end{equation}
The extra terms in the second line are the multiplicities $I_P(b,d)$ at the points of $V(b,d)$ where $a(P)=0$.
The comparison in Lemma~\ref{lem:g4-extra-local} is used only in the first line, where $a(P)\neq0$ at every point in the sum.
\end{proof}

\subsection{Proof of the main theorem}\label{sec:conclusion}

We can now prove the lower bound announced in Section~\ref{subsec:g4-strategy}.
From the total in~\eqref{eq:g4-bezout-total} we subtract the exact contribution of $Z_\infty$ in~\eqref{eq:g4-bezout-infty} and the upper bound for the contribution of $E$ in Proposition~\ref{prop:g4-extra-bound}.

\begin{proposition}\label{prop:g4-affine-exists}
For every odd prime $p$, we have
\[
 \sum_{P\in\mathcal S}I_P(h_0,h_1)\geq2e^2(3e-2)>0.
\]
In particular, there exist $U,V\in k$ such that
\[
 h_0(U,V,1)=h_1(U,V,1)=h_2(U,V,1)=0.
\]
\end{proposition}

\begin{proof}
By Lemma~\ref{lem:g4-bezout-infty}, we may use the identity~\eqref{eq:affine-intersection-balance} of Proposition~\ref{prop:finite-test}.
Applying Proposition~\ref{prop:g4-extra-bound} gives
\[
 \begin{aligned}
  \sum_{P\in\mathcal S}I_P(h_0,h_1)
  &=4pe^2-\sum_{P\in Z_\infty}I_P(h_0,h_1)
            -\sum_{P\in E}I_P(h_0,h_1)\\
  &\geq4pe^2-(p-1)e(e-1)-\sum_{P\in Z_\infty}I_P(h_0,h_1).
 \end{aligned}
\]
Since $p=2e+1$, we have $4pe^2-(p-1)e(e-1)=6e^2(e+1)$.
Both values in~\eqref{eq:g4-bezout-infty} are at most $10e^2$, since $4e(e+1)\leq8e^2$ and $10e^2-4e-2<10e^2$ for $e\geq1$.
Consequently,
\begin{equation}\label{eq:g4-affine-positive}
 \sum_{P\in\mathcal S}I_P(h_0,h_1)
 \geq6e^2(e+1)-10e^2=2e^2(3e-2)>0,
\end{equation}
where the last inequality follows from $3e-2\geq1$.

If $\mathcal S$ were empty, the sum on the left would be zero.
Thus $\mathcal S\neq\emptyset$.
Since every point of $\mathcal S$ has $T\neq0$, we may write any one of them as $[U:V:1]$.
The definition~\eqref{eq:g4-affine-set} then gives the three asserted equalities.
\end{proof}

Since~\eqref{eq:g4-affine-positive} counts points with their intersection multiplicities, it does not by itself give the same lower bound for $\#\mathcal S$.

\begin{proof}[Proof of Theorem~\ref{thm:main}]
Choose $[U:V:1]\in\mathcal S$ by Proposition~\ref{prop:g4-affine-exists} and recover $\lambda,\mu$ by~\eqref{eq:g4-inverse-parameters}.
Proposition~\ref{prop:g4-affine-reduction} shows that these parameters satisfy $\lambda\neq\mu$ and $\lambda,\mu\notin\{2,-2\}$ and that $H_{\lambda,\mu}$ is a supersingular hyperelliptic curve of genus $4$ whose automorphism group contains a subgroup isomorphic to
$\mathbf D_4$.
\end{proof}

\begin{example}[Characteristic $3$]\label{ex:char3}
Let $p=3$, so that $e=1$, and set $T=1$.
Recall that $S=U^2+V^2$ and $Q=U^2V^2$.
In this case
\[
 F(X)=X^5-X^4-SX^3+SX^2+QX-Q.
\]
Reading off the coefficients in~\eqref{eq:g4-M-def} gives
$(a,b,c,d)=(S,1,Q,-1)$, and hence
\[
 h_0=-S-Q,\qquad h_1=S-1,\qquad h_2=S^3-Q^2.
\]
The first two equations give $S=1$ and $Q=-1$, which also imply $h_2=0$.
Thus the three equations are equivalent to requiring $U^2,V^2$ to be the two roots of $z^2-z-1$.
Its discriminant is $5\equiv2\pmod3$, and neither $0$ nor $1$ is a root.
This verifies~\eqref{eq:g4-good-parameters} directly.

For each root $z$, the relation $z^2=z+1$ gives
\[
 (1-z)^2=2-z=2(1+z).
\]
Since $z\neq1$, it follows from~\eqref{eq:g4-inverse-parameters} and $U^2+V^2=1$ that
\[
 \lambda=\frac{2(1+U^2)(1-U^2)}{(1-U^2)^2}=1-U^2=V^2,\qquad \mu=\frac{2(1+V^2)(1-V^2)}{(1-V^2)^2}=1-V^2=U^2.
\]
Thus $\lambda+\mu=1$ and $\lambda\mu=-1$.
Substitution into~\eqref{eq:family} yields
\[
 \begin{aligned}
  f(u)&=(u-1)(u^2+\lambda u+1)(u^2+\mu u+1)=(u-1)(u^4+u^3+u^2+u+1)=u^5-1.
 \end{aligned}
\]
We obtain the curve $H_{\lambda,\mu}\colon y^2=x^{10}-1$.
\end{example}

\addedbegin
\section{Remarks on moduli and further problems}\label{sec:moduli}

We explain the remarks made at the end of Section~\ref{sec:intro}.
As before, $p$ is an odd prime and $k=\overline{\mathbb F}_p$.

\subsection{The supersingular locus in $\mathcal H_4$}\label{subsec:moduli-bounds}

Let $\mathcal H_4$ and $\mathcal A_4$ be the moduli spaces over $k$ of smooth hyperelliptic curves of genus $4$ and of principally polarized abelian varieties of dimension $4$; they have dimensions $7$ and $10$, respectively.
Each irreducible component of the supersingular locus $\mathcal A_4^{\mathrm{ss}}\subset\mathcal A_4$ has dimension $4$ by Li--Oort~\cite{LO}.
Let $\mathcal H_4^{\mathrm{ss}}\subset\mathcal H_4$ be its inverse image under the Torelli map, that is, the closed subset parametrizing supersingular curves.

\begin{proposition}\label{prop:ss-bounds}
For every odd prime $p$, the locus $\mathcal H_4^{\mathrm{ss}}$ is nonempty, and each of its irreducible components has dimension $1$ or $2$.
\end{proposition}

\begin{proof}
The locus is nonempty by Theorem~\ref{thm:main}, and the upper bound was recalled in Section~\ref{sec:intro}.
\revision{For the application of purity, we may pass to a finite cover obtained by adding a full symplectic level-$n$ structure, where $n\ge3$ and $p\nmid n$, so that a universal Jacobian exists.
This does not change the dimensions under consideration.}
By the purity theorem of de Jong--Oort~\revision{\cite[Theorem~4.1]{dJO}}, in a family over an irreducible base the locus where the Newton polygon differs from the generic one is empty or of pure codimension $1$.
Applying this repeatedly, we see that the codimension in $\mathcal H_4$ of an irreducible component of $\mathcal H_4^{\mathrm{ss}}$ is at most the number of steps in a chain of pairwise distinct symmetric Newton polygons \revision{with endpoints $(0,0)$ and $(8,4)$.}
There are eight such polygons, and two of them are not comparable (slopes $0$, $1$ and six times $1/2$; slopes $1/4$ and $3/4$), so a chain has at most six steps.
\revision{Thus every irreducible component has dimension at least $7-6=1$.
Together with the upper bound $2$, this proves the assertion.}
\end{proof}

\begin{remark}\label{rem:expected}
The lower bound $1$ equals $\dim\mathcal H_4+\dim\mathcal A_4^{\mathrm{ss}}-\dim\mathcal A_4$, the dimension expected for a proper intersection in $\mathcal A_4$.
For hyperelliptic curves of genus $g$, this count gives $(2g-1)+\lfloor g^2/4\rfloor-g(g+1)/2$, which is $1$ for $g=2,3,4$, is $0$ for $g=5$, and is negative for $g\geq6$; for $g=2,3$ it is the dimension of the supersingular locus (see Section~\ref{sec:intro} for $g=3$).
The assumption that $p$ is odd is necessary in Conjecture~\ref{conj:dim}: In characteristic $2$, the supersingular hyperelliptic curves of genus $4$ form the two-dimensional family $y^2+y=x^9+ax^5+bx^3$ \revision{by Scholten--Zhu~\cite[Theorem~1 and Table~1]{SZ}}.
\end{remark}

\begin{remark}\label{rem:np-strata}
The locus $\mathcal H_4^0\subset\mathcal H_4$ of curves of $p$-rank $0$ is pure of dimension $3$ by \revision{Glass--Pries~\cite[Proposition~1]{GP}},
and the Newton polygon of such a curve has slopes $(1/4,3/4)$ or $(1/3,1/2,2/3)$, or is supersingular.
If Conjecture~\ref{conj:dim} holds, then purity shows that these three strata have dimensions $3$, $2$ and $1$ on every irreducible component of $\mathcal H_4^0$ that meets $\mathcal H_4^{\mathrm{ss}}$; in particular, the first two polygons then occur for hyperelliptic curves of genus $4$ in every odd characteristic.
This consequence is easily confirmed by computer in small characteristic: for every odd prime $p\leq19$ and for each of these two Newton polygons, a random search finds a polynomial $f\in\mathbb F_p[x]$ of degree $9$ such that the curve $y^2=f(x)$ has that Newton polygon.
\end{remark}

\begin{remark}\label{rem:family-isolated}
Only finitely many members of the family $H_{\lambda,\mu}$ are supersingular.
Indeed, by the reduction in Sections~\ref{sec:family} and~\ref{subsec:g4-criterion} and by Proposition~\ref{prop:g4-affine-reduction}, the formula~\eqref{eq:g4-inverse-parameters} maps $\mathcal S$ four-to-one onto the set of pairs $(\lambda,\mu)$ for which $H_{\lambda,\mu}$ is supersingular, and $\mathcal S\subset Z$ is finite by Lemma~\ref{lem:g4-bezout-infty}.
By Proposition~\ref{prop:ss-bounds}, each curve in Theorem~\ref{thm:main} nevertheless belongs to a positive-dimensional family of supersingular hyperelliptic curves of genus $4$, all but finitely many of which are not isomorphic to any $H_{\lambda,\mu}$.
\end{remark}

\subsection{Problems}\label{subsec:moduli-problems}

We end with some problems suggested by this paper.

\begin{enumerate}[label=\textup{(\arabic*)}]
\item Prove Conjecture~\ref{conj:dim} and, more generally, determine the dimensions of the Newton polygon strata of $\mathcal H_4^0$.
The authors plan to study this problem in future work.
\item Determine the number of irreducible components of $\mathcal H_4^{\mathrm{ss}}$ and the automorphism group of the curve corresponding to the generic point of each component (for the moduli space of all curves of genus $4$, see~\cite{Dragutinovic}).
\item Determine, as a function of $p$, the number $\#\mathcal S/4$ of pairs $(\lambda,\mu)$ for which $H_{\lambda,\mu}$ is supersingular; the estimate~\eqref{eq:g4-affine-positive} only counts the points of $\mathcal S$ with multiplicity.
\item Determine the full automorphism groups of the supersingular curves $H_{\lambda,\mu}$, and decide for which $p$ one of them is superspecial, that is, for which $p$ the matrix $M$ of~\eqref{eq:g4-M-def} vanishes at a point $[U:V:1]$ at which $F$ is square-free (compare~\cite[arXiv version, Conjecture~1(1)]{OK}).
\item Does a supersingular hyperelliptic curve of genus $g\geq5$ exist in every odd characteristic (cf.\ Remark~\ref{rem:expected})?
\end{enumerate}
\addedend

\section*{Acknowledgements}
This work was supported by JSPS KAKENHI Grant Numbers JP23K12949, JP25K24402, JP26K22250 and by JST, CREST Grant Number JPMJCR2113, Japan.

\section*{Use of generative AI}
The second author used ChatGPT (OpenAI) to help carry out the proof strategy outlined in an earlier draft, in particular to compute and check the intersection multiplicities at infinity.
The second author also used ChatGPT to identify relevant literature and to help draft, translate, and revise the manuscript.
All three authors have reviewed the mathematical arguments and take full responsibility for the contents of this paper.



\end{document}